\documentclass[11pt]{elsarticle}

\usepackage[margin=1in]{geometry}

\usepackage{amsmath,amssymb,amsfonts}
\usepackage{amsthm}
\usepackage{bm}
\usepackage{cases}
\usepackage{bigints}
\usepackage{empheq}

\usepackage{graphicx}
\usepackage{graphics}     
\usepackage{multirow}
\usepackage{enumitem}

\usepackage{subcaption}

\usepackage{caption}

\usepackage{booktabs}

\usepackage[svgnames]{xcolor}
\usepackage{tcolorbox}

\definecolor{ProofBlue}{RGB}{0,0,255}

\usepackage[section]{algorithm}
\usepackage{algorithmicx}
\usepackage{algpseudocode}

\makeatletter
\newcommand{\algmargin}{\the\ALG@thistlm}
\makeatother
\newlength{\whilewidth}
\algdef{SE}[parWHILE]{parWhile}{EndparWhile}[1]
{\parbox[t]{\dimexpr\linewidth-\algmargin}{\hangindent\whilewidth\strut\algorithmicwhile\ #1\ \algorithmicdo\strut}}
{\algorithmicend\ \algorithmicwhile}\algnewcommand{\parState}[1]{\State\parbox[t]{\dimexpr\linewidth-\algmargin}{\strut #1\strut}}

\usepackage{natbib}

\usepackage{hyperref}
\hypersetup{
  colorlinks=true,
  linkcolor=ProofBlue,
  citecolor=ProofBlue,
  urlcolor=ProofBlue,
  filecolor=ProofBlue
}

\newtheorem{theorem}{Theorem}[section]
\newtheorem{thm}[theorem]{Theorem}
\newtheorem{lemmaa}[theorem]{\textbf{Lemma}}

\newtheorem{remark}{Remark}
\newtheorem{rem}[remark]{Remark}

\newcommand{\ag}{\mathrm{ag}}
\newcommand{\HdivSpace}{V}
\newcommand{\DGSpace}{Q}

\newcommand{\average}[1]{\ensuremath{\{\!\{#1\}\!\}}}
\newcommand{\jump}[1]{\ensuremath{[\![#1]\!]}}

\def\faceH1{\mathcal{E}_{\text{H1}}}

\newcommand{\lowH}{\mkern-1mu
  \raisebox{-0.1ex}[0pt][0pt]{\scalebox{0.9}[1]{$\scriptscriptstyle H$}}}

\def\star{*}

\newcommand{\Kout}{K_A^{\mathrm{out}}}
\newcommand{\Kin}{K_A^{\mathrm{in}}}
\newcommand{\ntilde}{\widetilde{\boldsymbol n}}

\newcommand{\RH}{{\mathcal R}_{\lowH}}
\newcommand{\QKPlus}{\DGSpace_{\lowH}^{\ag, k+1}}

\newcommand{\Rp}{R_{\lowH}}
\newcommand{\Ru}{{\boldsymbol R}_{\lowH}}

\newcommand{\IH}{{\bm{\mathcal{I}}}_{\lowH}}

\newcommand{\PiRT}{{\bm{\mathcal{J}}}_{\!\!\lowH}}
\newcommand{\PiQ}{\Pi_{Q_{\!\lowH}^{\ag}}}

\newcommand{\LiftAppr}{\widehat{\bm{\mathcal{L}}}_{\lowH}}
\newcommand{\Lift}{{\bm{\mathcal{L}}}_{\lowH}}

\newcommand{\uH}{\mathbf{u}_{\lowH}}
\newcommand{\vH}{\mathbf{v}_{\lowH}}
\newcommand{\pH}{p_{\lowH}}
\newcommand{\qH}{q_{\lowH}}
\newcommand{\Eu}{\boldsymbol{e}_{u}}
\newcommand{\Ep}{e_{p}}
\newcommand{\xiu}{\boldsymbol{\xi}_{u}}
\newcommand{\xip}{\xi_{p}}
\newcommand{\etau}{\boldsymbol{\eta}_{u}}

\newcommand{\divH}{\operatorname{div}_{\lowH}}

\begin{document}

\begin{frontmatter}

  \title{The Aggregated Grid Finite Element Method for the Mixed Poisson Problem}

\cortext[mycorrespondingauthor]{Corresponding author}
\author[lsec]{Wei Leng\corref{mycorrespondingauthor}}
\ead{wleng@lsec.cc.ac.cn}
\address[lsec]{Laboratory of Scientific and Engineering Computing, Chinese Academy of Sciences, Beijing 100190, China}

\begin{abstract}
  In this paper, we develop an aggregated mixed finite element method for the mixed Poisson problem on grids composed of polygonal aggregates of fine triangles. Each aggregate corresponds to a logical coarse triangle and has three polyline edges. The flux is approximated by a Raviart--Thomas polynomial field on each aggregate, with normal flux moments defined directly on the polyline edge of the aggregate, whereas the pressure is approximated by discontinuous polynomials. We employ a discontinuous Galerkin discretization on the aggregated grid. The novelty of the method is the use of higher order local reconstruction operators to define averages across the polyline edges, which extends the classical RT/DG discretization to aggregated grids with polyline edges. Under suitable geometric admissibility conditions, we prove the uniform unisolvence of the local flux degrees of freedom, and establish the inf--sup stability of the flux--pressure pair. We further derive a priori error estimates and provide numerical verification of the predicted convergence rates.
\end{abstract}

\end{frontmatter}

\section{Introduction}
\label{sec:introduction}

In classical mixed finite element methods for Darcy flow and the mixed Poisson problem, the flux is approximated by piecewise polynomial vector fields with continuous normal components across element interfaces, while the pressure is approximated by discontinuous piecewise polynomials. The standard finite element spaces for the flux variable on simplicial grids are the Raviart--Thomas and Brezzi--Douglas--Marini elements. These spaces are constructed so that the divergence operator maps the flux space onto the pressure space, and the mixed formulation yields a locally conservative numerical flux \cite{RaviartThomas1977,BDM1985,BrezziFortin1991,BoffiBrezziFortin2013}.

A number of approaches have been proposed to extend mixed discretization methods to polygonal and polyhedral grids. Mimetic finite difference methods represent fluxes by edge or face based degrees of freedom and construct local flux inner products satisfying polynomial consistency and grid uniform stability conditions \cite{BrezziBuffaLipnikov2009}. The mixed virtual element method extends the RT and BDM framework to general polygonal elements, by constructing $H(\operatorname{div})$-conforming spaces defined by local differential constraints and polynomial normal traces. The discrete bilinear forms are assembled from the degrees of freedom without explicitly evaluating the basis functions in element interiors \cite{BrezziFalkMarini2014,BeiraoBrezziMariniRusso2016HdivCurl,BeiraoBrezziMariniRusso2016Mixed}. Mixed and hybrid high order methods rely on polynomial unknowns on element faces and interiors, combined with local reconstruction operators, to achieve arbitrary order discrete schemes on general grids \cite{DiPietroErn2017Mixed,DiPietroErnLemaire2014,DiPietroErn2015HHO}. Hybridizable discontinuous Galerkin methods and hybridized mixed formulations transfer the global coupling onto unknowns on the grid skeleton \cite{CockburnGopalakrishnanLazarov2009}. Other approaches include the weak Galerkin methods, which define discrete differential operators using variables on elements and faces \cite{MuWangYe2015WG,LiuTavenerWang2018WG}, and $H(\operatorname{div})$-compatible spaces based on generalized barycentric coordinates, with polynomial corrections to obtain suitable divergence spaces \cite{Talischi2015Hdiv}.

A related line of work involves the construction of mixed finite element spaces on polygonal and polyhedral elements based on simplicial subdivisions or element agglomeration. Lin, Ye, and Zhang construct polytopal mixed elements by starting with Raviart--Thomas spaces on a simplicial subdivision and imposing a polynomial condition on the divergence over the entire polygon or polyhedron \cite{LinYeZhang2022MixedPolytopal}. Pasciak and Vassilevski construct nested finite element spaces on agglomerated grids that preserve the discrete de Rham sequence \cite{PasciakVassilevski2008}, providing a framework for coarse discretizations. Lashuk and Vassilevski further develop the coarse Raviart--Thomas spaces by constructing basis functions associated with coarse faces. These basis functions are constructed by solving a local mixed problem on each neighboring agglomerate \cite{LashukVassilevski2012}.

In this paper, we extend the aggregated grid discretization introduced in \cite{AggPoisson} to the mixed Poisson problem. On such an aggregated grid, each aggregate is a union of fine triangles, and its boundary consists of three polyline edges. We use a single Raviart--Thomas polynomial field in \(\mathrm{RT}_{k}\) over the whole aggregate for the flux, and a discontinuous pressure field of degree \(k\) for the pressure. The flux moments on the common polyline edge between neighboring aggregates are shared, so each aggregate has \(k+1\) normal flux moments on one polyline edge. Under the stated geometric admissibility assumptions and smallness conditions on the relative edge deviation, we prove the uniform unisolvence of the edge and interior degrees of freedom. The discrete formulation employs a discontinuous Galerkin discretization on the aggregated grid, with higher order local reconstructions on each aggregate used to evaluate averages along the polyline edges of the aggregates. We construct a commuting projection for the discrete divergence, prove the inf--sup stability of the flux--pressure pair, derive a priori error estimates, and numerically verify the predicted convergence rates.

We consider the first-order mixed formulation of the diffusion problem
on a bounded Lipschitz domain $\Omega\subset\mathbb R^2$.
Given a constant diffusion coefficient $\kappa>0$, a source term $f$,
and Dirichlet boundary data $g_D$, we seek a flux $\mathbf u$ and
a scalar field $p$ satisfying
\begin{alignat}{2}
  \kappa^{-1}\mathbf u + \nabla p
    &= \mathbf 0 &\quad& \text{in } \Omega,
    \label{eq:u_plus_grad_p}\\
  \nabla\cdot\mathbf u
    &= f &\quad& \text{in } \Omega,
    \label{eq:div_u_equal_f}\\
  p &= g_D &\quad& \text{on } \partial\Omega.
    \notag
\end{alignat}
For simplicity, we set $\kappa=1$ throughout the remainder of the paper.

The rest of the paper is organized as follows.  Section~\ref{sec:grid_discretization} introduces the aggregated grid and its geometric admissibility conditions, defines the aggregate finite element spaces for the flux and the pressure together with the reconstruction operators, and states the discrete mixed problem. Section~\ref{sec:stability-convergence} establishes stable unisolvence, derives interpolation estimates, and proves well posedness via the discrete inf--sup condition. It then constructs a commuting projection, and derives a priori error estimates for the flux and pressure.  Section~\ref{sec:mixed-poisson-experiments} presents numerical experiments on aggregated grids which confirm the predicted convergence rates. Finally, Section~\ref{sec:conclusion} draws conclusions and discusses possible future work.

\section{Grid and discretization}
\label{sec:grid_discretization}

In this section, we describe the aggregate grid and its geometric requirements, introduce the Raviart--Thomas space on the aggregate grid, and define the associated bilinear forms.

\subsection{Aggregated grid}
\label{subsec:grid}

We recall the aggregate geometry from \cite{AggPoisson}, including the definitions of the aggregates, virtual edges, normal directions, deviations, and projected coordinates. For the analysis that follows, we introduce additional conditions and derive a signed thin region identity.

Let $\mathcal T_{h}$ and $\mathcal T_{\lowH}$ be fine and coarse triangulations, respectively, with every vertex of $\mathcal T_{\lowH}$ also a vertex of $\mathcal T_h$. Each fine triangle is assigned to exactly one coarse triangle. For each $K\in\mathcal T_{\lowH}$, define
\[
  \mathcal T_h(K)
  :=
  \{T\in\mathcal T_h:T\text{ is assigned to }K\}.
\]
The corresponding \emph{aggregate element} is
\begin{equation}
  A_K
  :=
  \bigcup_{T\in\mathcal T_h(K)}\overline{T}. \notag
\end{equation}
We assume that each $A_K$ is nonempty and simply connected, and simply write \(A\) instead of \(A_K\) when no confusion arises. The aggregate grid is denoted by
\[
  \mathcal A_{\lowH}^{\mathrm{ag}}
  :=
  \{A_K:K\in\mathcal T_{\lowH}\}.
\]
Throughout, subscripts $h$ and $H$ refer to fine and coarse quantities, and $T$ and $K$ denote fine and coarse triangles, respectively.

\begin{figure}[ht]
  \centering
  \begin{subfigure}[t]{0.35\textwidth}
    \centering
    \includegraphics[width=\linewidth]{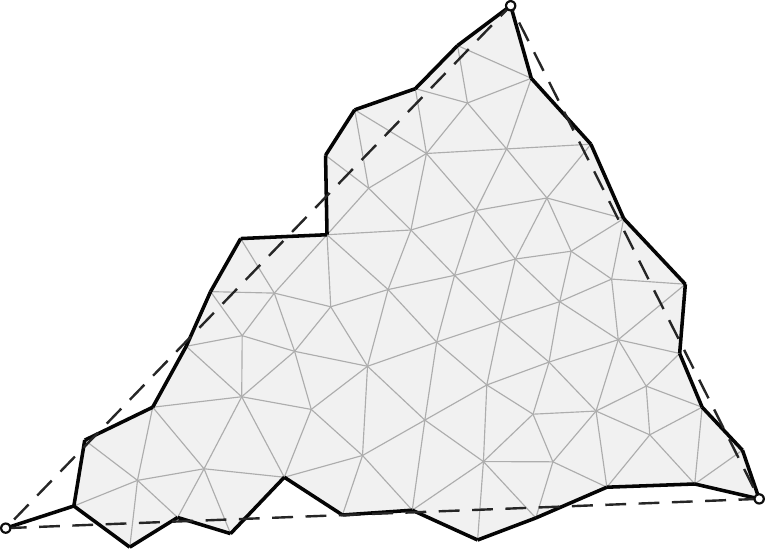}
    \caption{Interior aggregated element}
  \end{subfigure}
  \hspace{10pt}
  \begin{subfigure}[t]{0.35\textwidth}
    \centering
    \includegraphics[width=\linewidth]{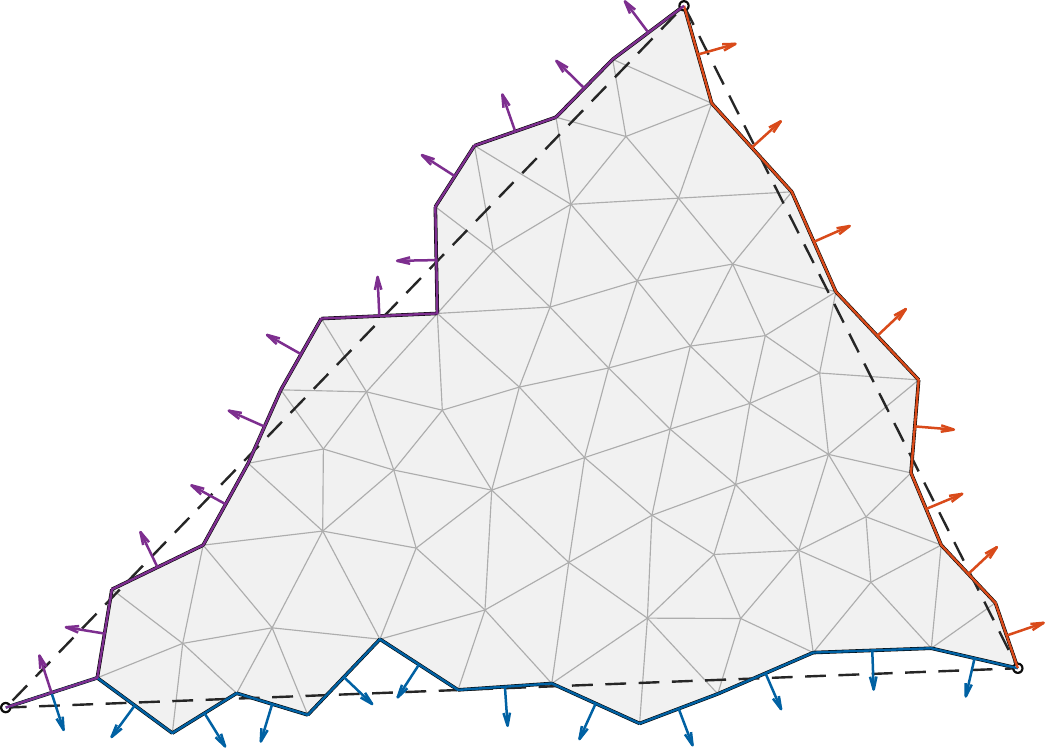}
    \caption{Outward normal of virtual edges}
  \end{subfigure}
  \\
  \vspace{5pt}
  \begin{subfigure}[t]{0.35\textwidth}
    \centering
    \includegraphics[width=.65\linewidth]{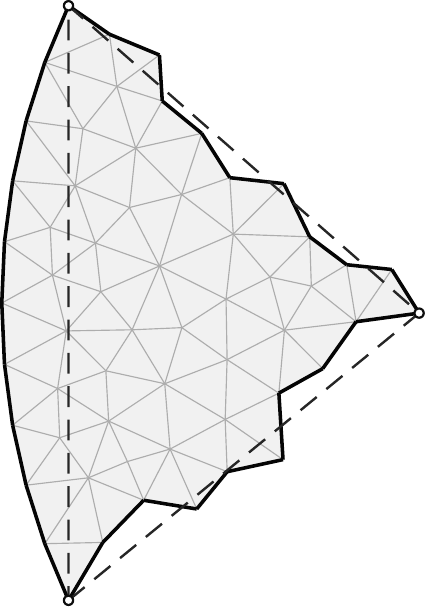}
    \caption{Boundary aggregated element}
  \end{subfigure}
  \hspace{10pt}
  \begin{subfigure}[t]{0.35\textwidth}
    \centering
    \includegraphics[width=\linewidth]{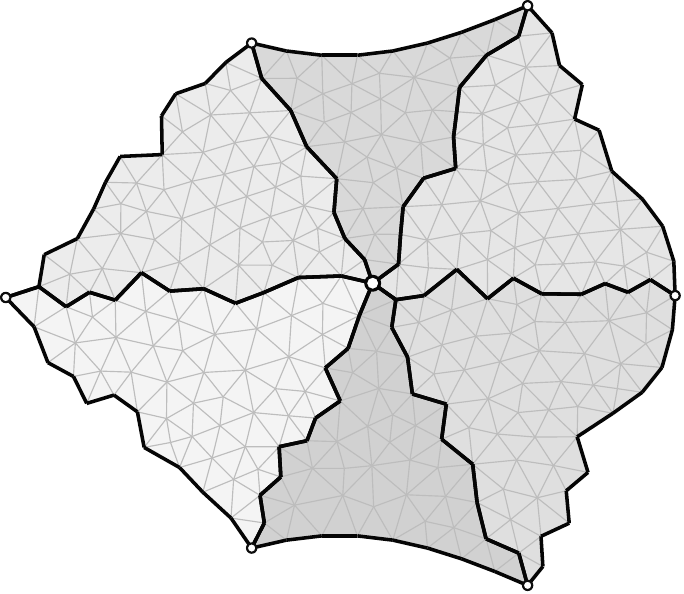}
    \caption{Aggregated elements around a node}
  \end{subfigure}
  \caption{
    Examples of aggregate elements. Small circles indicate macro vertices, thick solid lines represent virtual edges, and dashed lines denote the corresponding straight edges. As illustrated in panels (a) and (d), a virtual edge may contain fine grid edges that do not belong to the boundary of the associated aggregate.
    \label{fig:agg}  }
\end{figure}

The three \emph{macro vertices} of $A_K$ are the three vertices of $K$, denoted by $\mathcal V(K)$. Let us denote the set of three edges of the triangle $K$ as $\mathcal E(K)$.  For each coarse edge $e=[\boldsymbol a_e,\boldsymbol b_e]\in\mathcal E(K)$, oriented from $\boldsymbol a_e$ to $\boldsymbol b_e$, we associate an oriented discrete counterpart, called the \emph{virtual fine edge chain} (or simply \emph{virtual edge}),
\[
  \widetilde e
  =(\sigma_{e,1},\ldots,\sigma_{e,N_e}),
\]
which is a polyline in the fine grid connecting $\boldsymbol a_e$ to $\boldsymbol b_e$, with each $\sigma_{e,j}$ a fine grid edge. Consecutive fine edges share an endpoint, and no fine grid edge is repeated. We write
\[
  \mathcal E(A_K)
  :=
  \{\widetilde e:e\in\mathcal E(K)\}.
\]
If two coarse triangles $K$ and $K'$ share a coarse edge $e$, then the corresponding aggregates $A_K$ and $A_{K'}$ share the same virtual edge $\widetilde e$. Note that \(\widetilde e\) may not be completely contained in \(\partial A_K\), it may also contain fine grid edges on the boundaries of other aggregates, see Fig.~\ref{fig:agg} (a) and (d). When the context is clear, we use \(e\) in place of \(\widetilde e\) in subscripts. For example, \(\sigma_{e,j}\) denotes the \(j\)th segment of \(\widetilde e\).

We denote by $\mathcal E_{\lowH}$ all the edges of the grid $\mathcal T_{\lowH}$, and by $\mathcal E_{\lowH}^{\mathrm{ag}}$ all the virtual edges of aggregated grid $\mathcal A_{\lowH}^{\mathrm{ag}}$. We further denote by $\mathcal{E}_{\lowH}^{\ag,\circ}$ the set of interior aggregate edges, and by $\mathcal{E}_{\lowH}^{\ag,\partial}$ the set of boundary aggregate edges. Then
$$
\mathcal{E}_{\lowH}^{\ag} = \mathcal{E}_{\lowH}^{\ag,\circ} \cup \mathcal{E}_{\lowH}^{\ag,\partial}.
$$

We orient the boundary $\partial K$ counterclockwise and induce the orientation of each $e\in\mathcal E(K)$ accordingly. Let $\boldsymbol n_e$ denote the outward unit normal to $K$ along $e$, so that $\boldsymbol n_e$ points to the right of the oriented edge. The virtual edge $\widetilde e$ has the same orientation as $e$. On each segment $\sigma_{e,j}$ of $\widetilde e$, we define the outward unit normal vector $\ntilde_e$ to $A_K$, pointing to the right hand side of the segment with respect to its orientation. Therefore, $\ntilde_e$ is piecewise constant along $\widetilde e$. Note that since $\widetilde e$ need not be contained in $\partial A_K$, the term \emph{outward} here refers to the prescribed orientation rather than the actual geometric outward normal of $A_K$. We write \(\ntilde\) for \(\ntilde_e\) when the edge is clear from the context and \(\ntilde_A\) for the same normal oriented outward with respect to \(A\).  The outward normal \(\ntilde_e\) is illustrated in Fig.~\ref{fig:agg}(b).

The grids \(\mathcal T_h\) and \(\mathcal T_{\lowH}\) are assumed to be shape regular and quasi-uniform, with grid sizes
\[
  h:=\max_{T\in\mathcal T_h}\operatorname{diam}(T),
  \qquad
  H:=\max_{K\in\mathcal T_{\lowH}}\operatorname{diam}(K).
\]
The absolute deviation of a virtual edge $\widetilde e$ from its associated straight edge $e$ is
\[
  \rho_{\widetilde e}
  :=
  \max_{\boldsymbol{x}\in\widetilde e}
  \operatorname{dist}\!\bigl(\boldsymbol{x}, e\bigr).
\]
Thus $\widetilde e$ lies in a strip of width $2 \rho_{\widetilde e}$ around $e$. For each coarse triangle $K$, let $H_e(K)$ denote the altitude of $K$ relative to its edge $e$.  The relative deviation of $\widetilde e$ from $e$ is defined by
\[
  \delta_e := \frac{\rho_{\widetilde e}}{\min_{K:\,e\in\mathcal E(K)} H_e(K)},
\]
and the grid wide deviation parameter is
\begin{equation*}
  \delta_{\lowH}:=\max_{\widetilde e\in\mathcal E_{\lowH}^{\mathrm{ag}}}\delta_e.
\end{equation*}

Let $\Kin$ and $\widehat K_A^{\mathrm{out}}$ be the inward and outward offsets of $K$ by distance $\displaystyle \rho_A := \max_{\widetilde e \in \mathcal E(A)} \rho_{\widetilde e} $; both are homothetic to $K$ about its incenter, and they satisfy
\[
  \Kin \subseteq A \subseteq \widehat K_A^{\mathrm{out}}.
\]
The physical outer domain is defined as $\Kout:=\widehat K_A^{\mathrm{out}}\cap\overline\Omega$, so that
\[
  \Kin \subseteq A \subseteq \Kout \subseteq \overline\Omega.
\]

\begin{figure}[ht]
  \centering
  \includegraphics[width=0.4\linewidth]{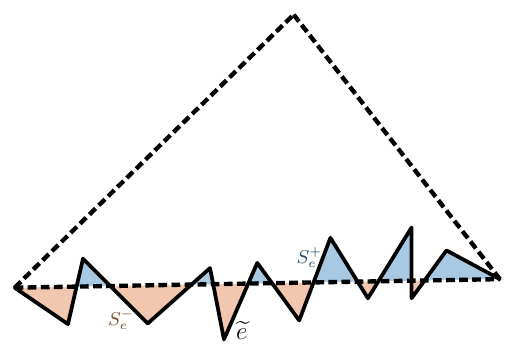}
  \caption{
Thin region between the virtual edge $\widetilde e$ and its associated straight edge $e$ of an aggregate. The blue and yellow regions denote \(S_e^+\) and \(S_e^-\), respectively.
\label{fig:signed_strip} }
\end{figure}

We use the thin region between $\widetilde e$ and $e$ to derive a divergence identity. Assume that the virtual edge $\widetilde e$ and its associated straight edge $e$ satisfy
\begin{equation}
    \widetilde e\cap
    \bigl(\operatorname{aff}(e)\setminus e\bigr)=\varnothing. \label{eq:thin_domain}
\end{equation}
  Let $F_e$ be the open half plane bounded by $\operatorname{aff}(e)$ with outward normal $\boldsymbol n_e$, and let $\widetilde F_e$ be the region bounded by $\widetilde e\cup(\operatorname{aff}(e)\setminus e)$ that agrees with $F_e$ outside a bounded set. Define
\begin{equation}
    S_e^+:=\widetilde F_e\setminus F_e,\qquad
    S_e^-:=F_e\setminus\widetilde F_e,\qquad
    S_e:=S_e^+\cup S_e^-, \notag
\end{equation}
  and set $\sigma_e=+1$ on $S_e^+$ and $\sigma_e=-1$ on $S_e^-$, see Fig.~\ref{fig:signed_strip} for illustration. For every sufficiently smooth vector field $\boldsymbol F$, the divergence theorem gives the signed thin region identity
\begin{equation}
    \label{eq:signed-strip-identity}
    \int_{\widetilde e}
    \boldsymbol F\cdot\ntilde\,\mathrm ds
    -
    \int_e
    \boldsymbol F\cdot\boldsymbol n_e\,\mathrm ds
    =
    \int_{S_e}
    \sigma_e\,\nabla\!\cdot\boldsymbol F\,\mathrm d\boldsymbol x.
\end{equation}
Moreover,
\[
    \int_{S_e}|\sigma_e|\,\mathrm d\boldsymbol x
    =|S_e|
    \lesssim H\rho_{\widetilde e}.
\]

For each straight edge $e=[\boldsymbol a_e,\boldsymbol b_e]\in\mathcal E(K)$, let
\[
  |e| :=|\boldsymbol b_e-\boldsymbol a_e|,
  \qquad
  \boldsymbol t_e:=
  \frac{\boldsymbol b_e-\boldsymbol a_e}{|e|}.
\]
The normalized tangential coordinate is defined as
\begin{equation}
  s_e(\boldsymbol x)
  :=
  \frac{(\boldsymbol x-\boldsymbol a_e)\cdot
  \boldsymbol t_e}{|e|}, \notag
\end{equation}
and the orthogonal projection onto the supporting line $\operatorname{aff}(e)$ is
\begin{equation}
  \pi_e(\boldsymbol x)
  :=
  \boldsymbol a_e+|e| s_e(\boldsymbol x)\boldsymbol t_e. \notag
\end{equation}
Thus $s_e(\boldsymbol a_e)=0$, $s_e(\boldsymbol b_e)=1$, and $\pi_e(\boldsymbol x)=\boldsymbol x$ for $\boldsymbol x\in e$.

\paragraph{Assumption (admissible aggregate family)}

We adopt the geometric framework of \cite{AggPoisson} and impose the following conditions on the grid family. The constants $M_{\mathrm{scan}}$ and $M_{\mathrm{proj}}$ are positive and uniform with respect to the grid sizes $h$ and $H$ and the choice of aggregate.

  \begin{enumerate}[label=\textnormal{(G\arabic*)},leftmargin=2.4em]
  \item \emph{Grid regularity:} The fine and coarse grids $\mathcal T_h$ and $\mathcal T_{\lowH}$ belong to uniformly shape regular, quasi-uniform families of triangulations, and the vertices of \(\mathcal{T}_{\lowH}\) are also vertices of \(\mathcal{T}_{h}\).
    
  \item \emph{Aggregate topology:} Every aggregate $A_K$ is a simply connected polygonal region.

  \item \emph{Edge fan admissibility.}
    Let $\alpha_0>0$ denote a uniform lower bound for the interior
    angles of the coarse triangles in $\mathcal T_{\lowH}$.
    For every virtual edge $\widetilde e$, the relative deviation
    and the maximum length of its constituent fine edges satisfy
    \begin{align}
      \delta_e
      &\le \frac12\sin\!\left(\frac{\alpha_0}{12}\right),
        \label{eq:fan-delta-small}\\
      \max_{1 \leq j \leq N_e} \ell_{e,j}
      &\le \left(\frac12-\delta_e\right)H_e
        \sin\!\left(\frac{\alpha_0}{24}\right),
        \label{eq:fan-edge-short}
    \end{align}
    where $\ell_{e,j}:=|\sigma_{e,j}|$.
    For each associated observation point $\boldsymbol p$,
    the scan multiplicity defined in~\cite{AggPoisson} is bounded
    by $M_{\mathrm{scan}}$, and the corresponding fan triangles
    satisfy
    \begin{equation}
      \label{eq:fan_bdry}
      F_{e,j}(\boldsymbol p)\subseteq\overline{\Omega},
      \qquad j=1,\ldots,N_e.
    \end{equation}

  \item \emph{Bounded projected variation:} For every virtual edge $\widetilde e$ with associated straight edge $e$, \eqref{eq:thin_domain} holds, and the normalized tangential coordinate $s_e$ satisfies
\begin{equation}
      \int_{\widetilde e} |\mathrm d s_e|
      \le M_{\mathrm{proj}}. \notag
    \end{equation}
  \end{enumerate}
  The aggregate elements of the aggregate grid that satisfy the above assumptions are called \textit{admissible aggregates}.  As in~\cite[Remark~1]{AggPoisson}, we assume that $\delta_{\lowH}(h)\to 0$ as $h\to 0$ for each fixed coarse grid $\mathcal T_{\lowH}$. Hence, sufficient refinement of the fine grid ensures that
\begin{equation}
  \label{eq:deltaH}
  \delta_{\lowH} < \delta_0,
\end{equation}
where $\delta_0>0$ is a threshold to be determined in the
subsequent analysis.

The following estimate for the extension of polynomials is taken from \cite[Lemma~2.1]{AggPoisson}, which adapts \cite[Lemma~2.4]{chen2021adaptive} to $\mathbb P_k$ polynomials on triangles.

\begin{lemmaa}\label{lem:aggregate-polynomial-extension}
  Under the assumed uniform bound on the relative deviation $\delta_{\lowH}$, let $A_K$ be an aggregate. Then, for every $p_k\in\mathbb P_k(A_K)$,
\begin{equation}
    \label{eq:polynomial-extension-A}
    \|p_k\|_{L^2(\Kout)}
    \le C\|p_k\|_{L^2(\Kin)}
    \le C\|p_k\|_{L^2(A_K)},
\end{equation}
where $p_k$ denotes its polynomial continuation outside $A_K$. The constant $C$ depends only on the fixed polynomial degree $k$ and the uniform geometric constants, and is independent of $h$, $H$, and the particular aggregate.
\end{lemmaa}

The following estimates for the normal flux follow from applying the scalar trace estimates in \cite[Theorem~2.3]{AggPoisson} componentwise to vector valued functions.

\begin{lemmaa}\label{cor:agg-rt-normal-trace} Under the aggregate admissibility assumptions (G1)--(G4), let $A\in\mathcal A_{\lowH}^{\mathrm{ag}}$.
Then, for every $\widetilde e\in\mathcal E(A)$ and every $\boldsymbol v\in[H^1(K_{A}^{\mathrm{out}})]^2$,
\begin{equation}
    \label{eq:normal-trace-H1}
    \|\boldsymbol v\cdot\ntilde_e
      \|_{L^2(\widetilde e)}
    \le
    C_{\mathrm{tr}}
    \left(
      H^{-1/2}\|\boldsymbol v\|_{L^2(K_{A}^{\mathrm{out}})}
      +
      H^{1/2}|\boldsymbol v|_{H^1(K_{A}^{\mathrm{out}})}
    \right).
\end{equation}
Moreover, for each fixed $k \ge 1$ and every $\boldsymbol v_k\in [\mathbb{P}_k(A)]^2$,
\begin{equation}
    \label{eq:normal-trace}
    \|\boldsymbol v_k\cdot\ntilde_e
      \|_{L^2(\widetilde e)}
    \le
    C_{\mathrm{tr},k}H^{-1/2}
    \|\boldsymbol v_k\|_{L^2(A)}.
\end{equation}
Here $C_{\mathrm{tr}}$ depends only on the uniform geometric constants, while $C_{\mathrm{tr},k}$ depends additionally on $k$. Both constants are independent of $h$, $H$, and the particular aggregate.
\end{lemmaa}

\subsection{Aggregated FEM space and bilinear form}
\label{subsec:space}

We first specify the local degrees of freedom of the aggregated $\mathrm{RT}_k$ element and show that they are unisolvent. Then, the global aggregated $\mathrm{RT}_k$ spaces are constructed along with the associated interpolation operator. Finally, we define a reconstruction operator and introduce the bilinear forms for the aggregated mixed finite element method.

\subsubsection{The degrees of freedom of aggregated $\mathrm{RT}_k$ }
\label{subsubsec:agg-rtk-stable-unisolvence}

For each aggregate $A=A_K$, define
\[
  \mathrm{RT}_k(A)
  := [\mathbb P_k(A)]^2
     + \boldsymbol x\,\mathbb P_k(A),
  \qquad k\ge0.
\]
Let us fix a basis $\{q_j\}_{j=1}^{k+1}$ of $\mathbb P_k([0,1])$. Set $N_c^{\mathrm{RT}}=k(k+1)$ for $k\ge1$, and let $\{\boldsymbol\rho_j\}_{j=1}^{N_c^{\mathrm{RT}}}$ be the basis of $[\mathbb P_{k-1}(K)]^2$ obtained from a fixed reference basis by an affine change of variables.

For $\boldsymbol v_k\in\mathrm{RT}_k(A)$, define the local degrees of freedom by
\begin{align}
  \mathsf D_{\widetilde e,j}^{\mathrm{RT}}(\boldsymbol v_k)
  &:= \frac{1}{|e|}\int_{\widetilde e}
      \boldsymbol v_k(\boldsymbol x)
      \cdot\ntilde \,
      q_j\!\left(s_e(\boldsymbol x)\right)\,
      \mathrm ds,
  && \widetilde e\in\mathcal E(A),\quad
     j=1,\ldots,k+1,
  \label{eq:edge-dof}
  \\[0.3em]
  \mathsf D_{A,j}^{\mathrm{RT}}(\boldsymbol v_k)
  &:= \frac{1}{|K|}\int_A
      \boldsymbol v_k(\boldsymbol x)
      \cdot\boldsymbol\rho_j(\boldsymbol x)\,
      \mathrm d\boldsymbol x,
  && j=1,\ldots,N_c^{\mathrm{RT}}.
  \label{eq:cell-dof}
\end{align}
Here $\ntilde$ is the chosen unit normal along $\widetilde e$ and $\mathrm ds$ is the arclength measure. There are no moments associated with the cells when $k=0$. Let $\mathcal D_A^{\mathrm{RT}}(\boldsymbol v_k)$ denote the vector of degrees of freedom defined by \eqref{eq:edge-dof}--\eqref{eq:cell-dof}.

\begin{theorem}
  \label{thm:agg-rtk-stable-unisolvence}
  Assume that the admissibility assumptions (G1)--(G4) hold for the aggregate grid, and let $\delta_{\lowH}$ denote the relative geometric deviation.  There exist constants $c_*,C_*,\delta_{\rm dof}>0$, depending only on $k$, the fixed edge and cell test bases, and the uniform geometric constants, such that, if
  \begin{equation}
    \label{eq:assumption_unisolve}
    \delta_{\lowH}\le\delta_{\rm dof},
  \end{equation}
  then
  \begin{equation}
    c_* H^{-1}\|\boldsymbol v_k\|_{L^2(A)}
    \le
    \|\mathcal D_A^{\mathrm{RT}}(\boldsymbol v_k)\|_{\ell^2}
    \le
    C_* H^{-1}\|\boldsymbol v_k\|_{L^2(A)}
    \qquad
    \forall \boldsymbol v_k\in\mathrm{RT}_k(A),
    \label{eq:agg-rtk-stable-unisolvence}
  \end{equation}
  for every aggregate $A=A_K$.
\end{theorem}
\begin{proof}
  We treat the degrees of freedom on the aggregated element as perturbations of those on the associated straight edge triangle.  Unisolvence follows by comparing the two systems of degrees of freedom.

  \emph{The reference degree of freedom system.} Let $\boldsymbol v_k\in\mathrm{RT}_k(A)$ be fixed. Its polynomial continuation lies in $\mathrm{RT}_k(K)$. We introduce the comparison functionals on $K$:
\begin{align}
    \mathsf D_{e,j}^{\mathrm{RT},0}(\boldsymbol v_k) 
    &:= 
    \frac{1}{|e|} 
    \int_e 
    \bigl(\boldsymbol v_k(\boldsymbol x)\cdot\boldsymbol n_e\bigr) 
    q_j\!\left(s_e(\boldsymbol x)\right)\,\mathrm ds, 
    && e\in\mathcal E(K),\quad j=1,\ldots,k+1, 
     \label{eq:edge-dof0} \\
    \mathsf D_{K,j}^{\mathrm{RT},0}(\boldsymbol v_k) 
    &:= 
    \frac{1}{|K|} 
    \int_K 
    \boldsymbol v_k(\boldsymbol x)\cdot 
    \boldsymbol\rho_j(\boldsymbol x)\,\mathrm d\boldsymbol x, 
    && j=1,\ldots,N_c^{\mathrm{RT}}. \label{eq:cell-dof0}
\end{align}
Here $\boldsymbol n_e$ and $\ntilde$ are induced by the same orientation of the endpoints of $e$ and $\widetilde e$. When $k=0$, there are no cell moments. Let us denote the resulting vector of degrees of freedom as $\mathcal D_0^{\mathrm{RT}}(\boldsymbol v_k)$.

  This is the usual set of unisolvent $\mathrm{RT}_k$ functionals on the straight edged triangle. Finite dimensional norm equivalence after affine scaling to a reference triangle, together with the uniform polynomial norm equivalence \eqref{eq:polynomial-extension-A} between $K$ and $A$, gives constants $c_0,C_0>0$ such that
\begin{equation}
    c_0 H^{-1}\|\boldsymbol v_k\|_{L^2(A)}
    \le
    \|\mathcal D_0^{\mathrm{RT}}(\boldsymbol v_k)\|_{\ell^2}
    \le
    C_0 H^{-1}\|\boldsymbol v_k\|_{L^2(A)}
    \qquad
    \forall \boldsymbol v_k\in\mathrm{RT}_k(A).
    \label{eq:agg-rtk-straight-stability}
\end{equation}

  \emph{Perturbation estimates.} Next we estimate the differences between the aggregated functionals \eqref{eq:edge-dof}--\eqref{eq:cell-dof} and their counterparts \eqref{eq:edge-dof0}--\eqref{eq:cell-dof0} on $K$. For the \emph{edge moments}, we apply Green's formula in the signed thin region $S_e$ between $\widetilde e$ and $e$.

Since
\[
    \nabla s_e=\frac{\boldsymbol t_e}{|e|},
    \qquad
    \nabla\bigl(q_j(s_e)\bigr)
    =
    \frac{1}{|e|}q_j'(s_e)\boldsymbol t_e,
    \qquad \text{for } j=1,\ldots,k+1,
\]
the identity \eqref{eq:signed-strip-identity} for the signed thin region flux gives
\begin{align}
    R_{e,j}(\boldsymbol v_k)
    &:=
    \mathsf D_{\widetilde e,j}^{\mathrm{RT}}(\boldsymbol v_k)
    -
    \mathsf D_{e,j}^{\mathrm{RT},0}(\boldsymbol v_k)
    \notag \\
    &=
    \frac{1}{|e|}
    \int_{S_e}
    \nabla\cdot
      \bigl(q_j(s_e)\boldsymbol v_k\bigr)
      \,
      \sigma_{ e}(\boldsymbol x)
    \mathrm d\boldsymbol x \notag \\
    &=
    \frac{1}{|e|}
    \int_{S_e}
    \left[
      q_j(s_e)\,\nabla\cdot\boldsymbol v_k
      +
      \frac{1}{|e|}q_j'(s_e)\,
      \boldsymbol v_k\cdot\boldsymbol t_e
      \right]
      \,
      \sigma_{ e}(\boldsymbol x)
      \mathrm d\boldsymbol x,
    \label{eq:agg-rtk-edge-remainder}
\end{align}
for $j=1,\ldots,k+1$.

Because $\mathrm{RT}_k(A)\subset[\mathbb P_{k+1}(A)]^2$, the scaled polynomial inverse estimates and \eqref{eq:polynomial-extension-A}, applied componentwise with polynomial degree $k+1$, give
\begin{equation}
    \|\boldsymbol v_k\|_{L^\infty(\Kout)}
    +
    H\|\nabla\cdot\boldsymbol v_k\|_{L^\infty(\Kout)}
    \le
    C H^{-1}\|\boldsymbol v_k\|_{L^2(A)}.
    \label{eq:agg-rtk-strip-inverse}
\end{equation}
For fixed $k$, the functions $q_j(s_e)$ and $q_j'(s_e)$ are uniformly bounded on $S_e$ because $s_e(\boldsymbol x)$ for $\boldsymbol x\in S_e$ lies in a uniformly bounded interval. Consequently, using $|e|\simeq H$, \eqref{eq:agg-rtk-edge-remainder} and \eqref{eq:agg-rtk-strip-inverse}, we obtain for $j=1,\ldots,k+1$
\begin{align}
    |R_{e,j}(\boldsymbol v_k)| 
    &\le 
    \frac{C}{|e|}|S_e| 
    \left( 
      \|\nabla\cdot\boldsymbol v_k\|_{L^\infty(\Kout)} 
      + 
      H^{-1}\|\boldsymbol v_k\|_{L^\infty(\Kout)} 
    \right) \notag
    \\
    &\le 
    C \delta_{\lowH} H^{-1} 
    \|\boldsymbol v_k\|_{L^2(A)}. \label{eq:edge-remainder} 
\end{align}

  We now turn to the estimation of \emph{cell moments} when $k\ge1$. Set
\[
    S_A:=\Kout\setminus\Kin.
\]
The geometric assumptions imply
\[
    A\mathbin{\triangle}K\subset S_A,
    \qquad
    |S_A|\le C\delta_{\lowH} H^2,
\]
where
\[
    A\mathbin{\triangle}K
    :=
    (A\setminus K)\cup(K\setminus A).
\]
Therefore \eqref{eq:agg-rtk-strip-inverse} gives
\[
    \|\boldsymbol v_k\|_{L^2(S_A)}^2
    \le
    |S_A|\,
    \|\boldsymbol v_k\|_{L^\infty(\Kout)}^2
    \le
    C\delta_{\lowH}\|\boldsymbol v_k\|_{L^2(A)}^2.
\]
The scaled cell test polynomials $\boldsymbol\rho_j$ have uniformly bounded $L^\infty(\Kout)$ norms. Hence the cell moment remainder
\[
    R_{A,j}(\boldsymbol v_k)
    :=
    \mathsf D_{A,j}^{\mathrm{RT}}(\boldsymbol v_k)
    -
    \mathsf D_{K,j}^{\mathrm{RT},0}(\boldsymbol v_k),
    \qquad j=1,\ldots,N_c^{\mathrm{RT}},
\]
satisfies
\begin{align}
    |R_{A,j}(\boldsymbol v_k)| 
    &\le 
    C H^{-2}|S_A|^{1/2} 
    \|\boldsymbol v_k\|_{L^2(S_A)} 
    \notag \\
    &\le 
    C\delta_{\lowH} H^{-1} 
    \|\boldsymbol v_k\|_{L^2(A)}. \label{eq:cell-remainder} 
\end{align}

Combining the edge estimate \eqref{eq:edge-remainder} and cell estimate \eqref{eq:cell-remainder} gives
\begin{equation}
    \left\|
      \mathcal D_A^{\mathrm{RT}}(\boldsymbol v_k)
      -
      \mathcal D_0^{\mathrm{RT}}(\boldsymbol v_k)
    \right\|_{\ell^2}
    \le
    C_{\mathrm{pert}}\delta_{\lowH} H^{-1}
    \|\boldsymbol v_k\|_{L^2(A)}, \notag
\end{equation}
where the dependence on geometric constants in (G1)--(G4) is included in $C_{\mathrm{pert}}$. Together with \eqref{eq:agg-rtk-straight-stability}, this yields
\begin{align*}
    \|\mathcal D_A^{\mathrm{RT}}(\boldsymbol v_k)\|_{\ell^2}
    &\ge
    \|\mathcal D_0^{\mathrm{RT}}(\boldsymbol v_k)\|_{\ell^2}
    -
    \left\|
      \mathcal D_A^{\mathrm{RT}}(\boldsymbol v_k)
      -
      \mathcal D_0^{\mathrm{RT}}(\boldsymbol v_k)
    \right\|_{\ell^2}
    \\
    &\ge
    (c_0-C_{\mathrm{pert}}\delta_{\lowH})
    H^{-1}\|\boldsymbol v_k\|_{L^2(A)}.
\end{align*}
By choosing $\delta_{\rm dof}>0$ sufficiently small so that $C_{\mathrm{pert}}\delta_{\rm dof}\le c_0/2$ and setting $c_*:=c_0/2$, we obtain the desired lower bound. The upper bound is proved in the same way, with
\[
    C_*:=C_0+C_{\mathrm{pert}}\delta_{\rm dof}.
\]
This proves \eqref{eq:agg-rtk-stable-unisolvence}.

\end{proof}

Consequently, the degrees of freedom \eqref{eq:edge-dof}--\eqref{eq:cell-dof} are unisolvent for $\mathrm{RT}_k(A)$. These constants are independent of the grid sizes and the specific admissible aggregate configuration. Note that we make no claims about the uniformity of the results with respect to $k$.

\begin{figure}[ht]
  \centering
  \begin{subfigure}[t]{0.30\textwidth}
    \centering
    \includegraphics[width=\linewidth]{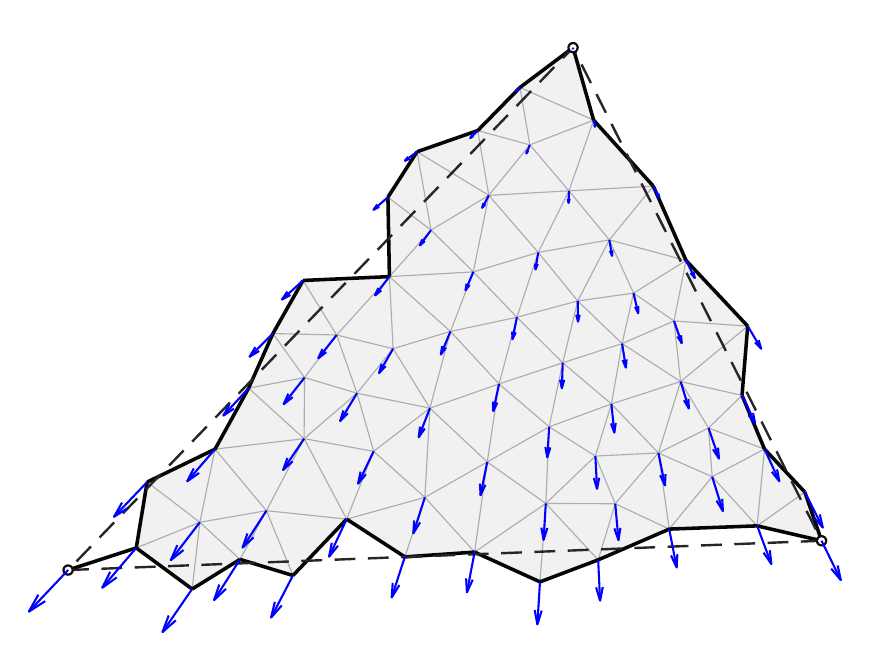}
  \end{subfigure}
  \hspace{10pt}
  \begin{subfigure}[t]{0.30\textwidth}
    \centering
    \includegraphics[width=\linewidth]{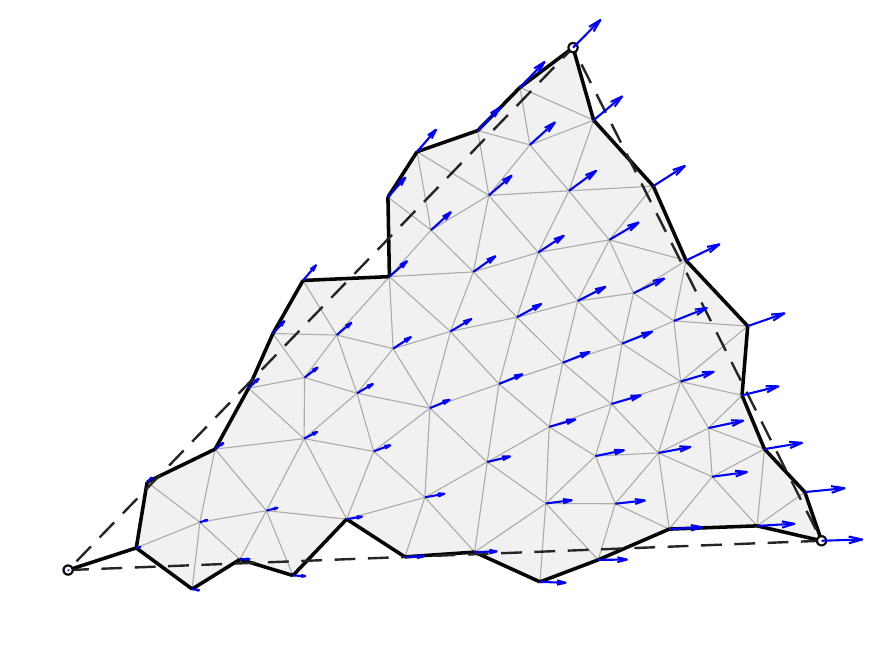}
  \end{subfigure}
  \hspace{10pt}
  \begin{subfigure}[t]{0.30\textwidth}
    \centering
    \includegraphics[width=\linewidth]{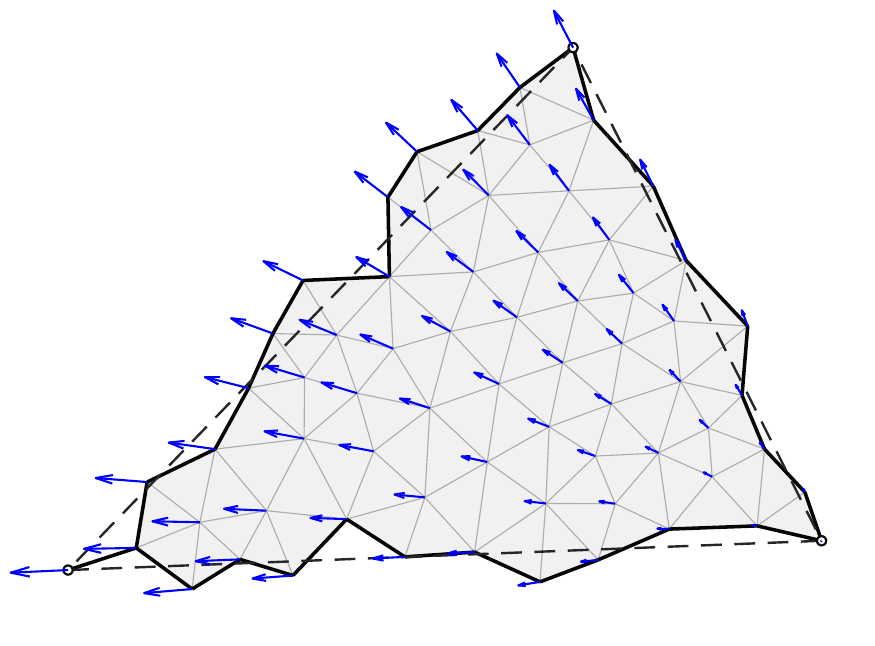}
  \end{subfigure}
  \caption{
    The three local aggregate $\mathrm{RT}_0$ basis functions on an interior aggregate. Blue arrows indicate direction and magnitude using a common scale. Solid black lines mark the virtual edges, while dashed lines show the coarse triangle. These functions span the usual $\mathrm{RT}_0$ space but are normalized on the virtual edges: $\displaystyle \frac{1}{|e_{i'}|} \int_{\widetilde e_{i'}} \boldsymbol{\phi}_i \cdot \ntilde\,ds = \delta_{i\,{i'}}$, rather than on the straight coarse edges.
    \label{fig:agg-rt-basis}
  }
\end{figure}

The unisolvence of the degrees of freedom \eqref{eq:edge-dof}--\eqref{eq:cell-dof} implies that they uniquely determine a local basis $\{\boldsymbol\phi_{A,j}\}_{j=1}^{N^{\mathrm{RT}}}$ of $\mathrm{RT}_k(A)$, where $N^{\mathrm{RT}}:=\dim\mathrm{RT}_k(A)$. This basis satisfies
\begin{equation}
  \left[
    \mathcal D_A^{\mathrm{RT}}(\boldsymbol\phi_{A,j})
  \right]_i
  = \delta_{ij},
  \qquad i,j=1,\ldots,N^{\mathrm{RT}}, \notag
\end{equation}
where $[\cdot]_i$ denotes the $i$th component and $\delta_{ij}$ is the Kronecker delta. The basis functions can be computed by expanding them in a fixed polynomial basis of $\mathrm{RT}_k(A)$ and solving the resulting nonsingular linear systems. Representative local basis functions of $\mathrm{RT}_0$ are illustrated in Fig.~\ref{fig:agg-rt-basis}.

\subsubsection{Global spaces}

The global aggregated Raviart--Thomas space is obtained by requiring the normal flux moments on each interior virtual edge to be single valued, while leaving the cell moments local. Specifically, we define
\begin{equation}
\label{eq:Hdiv_agg}
\HdivSpace_{\lowH}^{\ag}
:=
\left\{
\boldsymbol v_{\lowH}\in L^2(\Omega)^2:
\begin{array}{ll}
\boldsymbol v_{\lowH}|_A\in \mathrm{RT}_k(A),
&
\text{for every }A\in\mathcal A_{\lowH}^{\mathrm{ag}},
\\[6pt]
\mathsf D_{\widetilde e,j}^{\mathrm{RT}}
(\boldsymbol v_{\lowH}|_A)
=
\mathsf D_{\widetilde e,j}^{\mathrm{RT}}
(\boldsymbol v_{\lowH}|_{A'}),
&
\begin{array}{@{}l@{}}
\text{for every interior virtual edge }\widetilde e\\
\text{shared by }A\text{ and }A',
\quad j=1,\ldots,k+1 .
\end{array}
\end{array}
\right\}.
\end{equation}
The global broken scalar space for the mixed problem is given by
\begin{equation}
\DGSpace_{\lowH}^{\ag}
:=
\left\{
p_{\lowH}\in L^2(\Omega):
p_{\lowH}|_A\in \mathbb{P}_k(A)
\right\}. \notag
\end{equation}

For a scalar function $v$ and a vector field $\boldsymbol q$ of sufficient regularity on each aggregate, we define the broken gradient and divergence by
\[
  (\nabla_{\lowH} v)|_A := \nabla(v|_A),
  \qquad
  (\nabla_{\lowH} \cdot\boldsymbol q)|_A
  := \nabla\cdot(\boldsymbol q|_A),
  \qquad A\in\mathcal A_{\lowH}^{\mathrm{ag}}.
\]

The functions in space \eqref{eq:Hdiv_agg} satisfy the following estimate.
\begin{lemmaa}\label{lem:ag-rt-flux-jump-pairing}
  Let $\widetilde e$ be an interior virtual edge shared by two admissible aggregates $A^+$ and $A^-$, and set $\omega_{\widetilde e}:=A^+\cup A^-$. Suppose $k\ge0$ and $\uH\in\HdivSpace_{\lowH}^{\ag}$. Then, for either $A\in\{A^+,A^-\}$ and every $p_{k+1}\in\mathbb P_{k+1}(A)$,
\begin{equation}
    \label{eq:ag-rt-flux-jump-pairing}
    \bigl|\langle \jump{\uH \cdot \ntilde},p_{k+1}\rangle_{\widetilde{e}}\bigr|
    \le C\delta_{e}
       \|\uH\|_{0,\omega_{\widetilde e}}
       \|\nabla p_{k+1}\|_{0,A}
    \le C\frac{\delta_{e}}{H}
       \|\uH\|_{0,\omega_{\widetilde e}}
       \|p_{k+1}\|_{0,A}.
\end{equation}
The constant depends only on $k$ and the uniform geometric constants, and is independent of $h$, $H$ and $\delta_{e}$.
\end{lemmaa}

\begin{proof}
  Fix $A\in\{A^+,A^-\}$. Throughout the proof, the orientations of \(e\) and \(\widetilde e\), and hence the normals \(\boldsymbol n_e\), \(\ntilde_e\), and the regions \(S_e\), are understood with respect to \(A\). Set $\boldsymbol d_{\lowH}:=\uH^+-\uH^-$, so that $\jump{\uH \cdot \ntilde}=\boldsymbol d_{\lowH}\cdot\ntilde$, where  $\uH^{\pm}$ denotes the polynomial continuation of $\uH|_{A^\pm}$ on $S_e$.

On a straight edge $e$, let $\Pi_e^k$ denote the $L^2(e)$ projection onto $\mathbb P_k(e)$, and define
\begin{equation}
    {\overline p}_{k+1}:= \Pi_e^k(p_{k+1}|_e)  \circ\pi_e,
    \label{eq:trace_projetion}
\end{equation}
  and denote the difference as
\[
    z:=p_{k+1}-{\overline p}_{k+1},
\]
  then the RT normal trace property $(\boldsymbol d_{\lowH}\cdot\boldsymbol n_e)|_e\in\mathbb P_k(e)$ and projection orthogonality imply
\begin{equation}
    \label{eq:wnz}
    \int_e(\boldsymbol d_{\lowH}\cdot\boldsymbol n_e)\, z\,\mathrm ds=0.
\end{equation}

  On the virtual edge $\widetilde e$, moment continuity yields
\begin{equation}
    \label{eq:jump_pk1}
    \langle \jump{\uH \cdot \ntilde},p_{k+1}\rangle_{\widetilde{e}}
    =\langle \jump{\uH \cdot \ntilde},z\rangle_{\widetilde{e}}.
\end{equation}
Therefore, \eqref{eq:wnz} and \eqref{eq:jump_pk1}, together with the signed thin region flux identity \eqref{eq:signed-strip-identity}, yield
\begin{align}
    \langle \jump{\uH \cdot \ntilde},p_{k+1}\rangle_{\widetilde{e}}
    &= \langle \boldsymbol d_{\lowH} \cdot \ntilde  ,z  \rangle_{\widetilde{e}}
    - \langle \boldsymbol d_{\lowH} \cdot \boldsymbol n, z \rangle_{e} \notag \\
    &=\int_{S_e}\nabla\!\cdot(\boldsymbol d_{\lowH} z)\, \sigma_e(\boldsymbol x) \, \mathrm dx \notag \\
    &=\int_{S_e}
    \bigl[(\nabla\!\cdot\boldsymbol d_{\lowH})z
      +\boldsymbol d_{\lowH}\cdot\nabla z\bigr]\, \sigma_e(\boldsymbol x) \,   \mathrm dx.
      \label{eq:jump_uH_p_k1}
\end{align}
Applying scaled polynomial inverse estimates, we have
\begin{align}
    \|\boldsymbol d_{\lowH}\|_{L^\infty(S_e)}
    +H\|\nabla\!\cdot\boldsymbol d_{\lowH}\|_{L^\infty(S_e)}
    \le CH^{-1}\|\uH\|_{0,\omega_{\widetilde e}},
    \label{eq:ploy_w}
    \\
    \|p_{k+1}\|_{L^\infty(S_e)}
    +H\|\nabla p_{k+1}\|_{L^\infty(S_e)}
    \le C H^{-1}\|p_{k+1}\|_{0,A}.
    \label{eq:ploy_p_k1}
\end{align}
  By the trace projection \eqref{eq:trace_projetion} we have
\begin{align*}
    \|{\overline p}_{k+1}\|_{L^\infty(S_e)}
    +H\|\nabla{\overline p}_{k+1}\|_{L^\infty(S_e)}
    &\le CH^{-1/2}\| \Pi_e^k(p_{k+1}|_e) \|_{0,e}\\
    &\le CH^{-1/2}\|p_{k+1}\|_{0,e}
      \le CH^{-1}\|p_{k+1}\|_{0,A}.
\end{align*}
  Combining this with \eqref{eq:ploy_p_k1}, we obtain
\begin{align*}
    \|z\|_{L^\infty(S_e)}
    +H\|\nabla z\|_{L^\infty(S_e)}
    \le CH^{-1}\|p_{k+1}\|_{0,A}.  
\end{align*}
  Since the trace projection \eqref{eq:trace_projetion} reproduces constants, by the scaled polynomial Poincar\'e inequality, we further have
\begin{equation}
    \|z\|_{L^\infty(S_e)}
    +H\|\nabla z\|_{L^\infty(S_e)}
    \le C\|\nabla p_{k+1}\|_{0,A}.
    \label{eq:z_bound}
\end{equation}

Using the bounds \eqref{eq:ploy_w} and \eqref{eq:z_bound} in \eqref{eq:jump_uH_p_k1}, with $|S_e|\le C\delta_{e} H^2$ we have
\begin{align*}
    |\langle [\![\boldsymbol u_{\lowH}\cdot\ntilde]\!],p_{k+1}\rangle_{\widetilde e}|
    &\le |S_e|
      \left(\|\nabla\!\cdot\boldsymbol d_{\lowH}\|_\infty\|z\|_\infty
      +\|\boldsymbol d_{\lowH}\|_\infty\|\nabla z\|_\infty\right)\\
    &\le C\delta_{e} H^2
      \left(H^{-2}\|\boldsymbol u_{\lowH}\|_{0,\omega_{\widetilde e}} \|\nabla p_{k+1}\|_{0,A}
      +H^{-1}\|\boldsymbol u_{\lowH}\|_{0,\omega_{\widetilde e}} H^{-1}\|\nabla p_{k+1}\|_{0,A}\right)\\
    &\le C\delta_{e} \|\boldsymbol u_{\lowH}\|_{0,\omega_{\widetilde e}}\|\nabla p_{k+1}\|_{0,A},
\end{align*}
  and \eqref{eq:ag-rt-flux-jump-pairing} is proved.
\end{proof}

\subsubsection{Reconstruction operator}

Next, we define a local scalar reconstruction that preserves the prescribed lower order moments and fits a given gradient field. For a fixed aggregate element $A$, let $\Pi_{A}^{k} : L^2(A)\to\mathbb P_k(A)$ be the $L^2(A)$ projection and set
\[
  Z_{k+1}(A)
  :=
  \{z_{k+1} \in\mathbb P_{k+1}(A): \Pi_A^k z_{k+1}=0\}.
\]
For $p_k \in\mathbb P_k(A)$ and $\boldsymbol\xi\in [L^2(A)]^2$, we define the following reconstruction operator
\begin{equation}
  \label{eq:enhanced-reconstruction-local}
  \mathcal R_A(p_k,\boldsymbol\xi)
  :=
  \underset{
    \substack{v\in\mathbb P_{k+1}(A)\\ \Pi_A^k v=p_k}
  }{\operatorname{arg\,min}}
  \frac12\|\nabla v-\boldsymbol\xi\|_{0,A}^2.
\end{equation}
Since any constant in $Z_{k+1}(A)$ is zero, $\|\nabla z_{k+1}\|_{0,A}$ is a norm on $Z_{k+1}(A)$.  For the minimization problem \eqref{eq:enhanced-reconstruction-local}, the constraint set is $p_k + Z_{k+1}(A)$, so the objective is a strictly convex, coercive quadratic on a finite dimensional affine space, hence the minimizer exists and is unique.

Taking variations in $Z_{k+1}(A)$ gives the necessary and sufficient optimality conditions
\begin{align}
  (\nabla\mathcal R_A(p_k,\boldsymbol\xi),\nabla z_{k+1})_A
  &=
    (\boldsymbol\xi,\nabla z_{k+1})_A,
  &&\forall z_{k+1}\in Z_{k+1}(A),
     \label{eq:enhanced-reconstruction-optimality-a}
  \\
  \Pi_A^k \mathcal R_A(p_k,\boldsymbol\xi)
  &=p_k.
    \label{eq:enhanced-reconstruction-optimality-b}
\end{align}
Thus the $\mathbb P_k(A)$ moments are prescribed by $p_k$, while the component in $Z_{k+1}(A)$ is determined by the gradient fitting condition.

Since $\Pi_A^k$ is the $L^2(A)$ orthogonal projection onto $\mathbb P_k(A)$, every $z_{k+1}\in Z_{k+1}(A)$ has zero mean,
\[
  (z_{k+1},1)_A
  =
  (\Pi_A^k z_{k+1},1)_A
  =
  0.
\]
Therefore, the scaled Poincar\'e inequality on the inner triangle and the uniform polynomial norm equivalence \eqref{eq:polynomial-extension-A} imply that
\begin{equation}
  \label{eq:agg-reconstruction-poincare}
  \|z_{k+1}\|_{0,A}
  \le C H_A\|\nabla z_{k+1}\|_{0,A}
  \qquad
  \forall z_{k+1}\in Z_{k+1}(A),
  \qquad
  H_A:=\operatorname{diam}(A),
\end{equation}
where $C$ depends only on $k$ and the aggregate admissibility constants.

For convenience, we denote the scalar input and vector input components of the local reconstruction by
\begin{equation}
  R_A(p_k)
  :=\mathcal R_A(p_k,\mathbf0),
  \qquad
  \boldsymbol R_A(\boldsymbol\xi)
  :=\mathcal R_A(0,\boldsymbol\xi). \notag
\end{equation}
Both operators map into $\mathbb P_{k+1}(A)$, and linearity gives
\[
  \mathcal R_A(p_k,\boldsymbol\xi)
  =R_A(p_k)+\boldsymbol R_A(\boldsymbol\xi).
\]
The scalar input reconstruction preserves constants:
\begin{equation*}
  R_A(1)=1.
\end{equation*}
However, it does not, in general, reproduce nonconstant polynomials in $\mathbb P_k(A)$ for $k\ge1$, even when $A$ is a triangle.

\begin{lemmaa}\label{lem:enhanced-reconstruction-components} For every admissible aggregate $A$, every $p_k\in\mathbb P_k(A)$, and every $\boldsymbol\xi\in [L^2(A)]^2$, the reconstruction components satisfy
\begin{align}
    \Pi_A^k\bigl(R_A(p_k)\bigr)
    &=p_k,
    \label{eq:reconstruction-p-projection}\\
    \Pi_A^k\bigl(\boldsymbol R_A(\boldsymbol\xi)\bigr)
    &=0.
    \label{eq:reconstruction-zero-xi-projection}
\end{align}
  The scalar input component satisfies
\begin{align}
    \|R_A(p_k)-p_k\|_{0,A}
    +H_A\|\nabla(R_A(p_k)-p_k)\|_{0,A}
    &\le
    C H_A\|\nabla p_k\|_{0,A},
    \label{eq:reconstruction-scalar-correction}\\
    \|R_A(p_k)\|_{0,A}
    +H_A\|\nabla R_A(p_k)\|_{0,A}
    &\le
    C\|p_k\|_{0,A},
    \label{eq:reconstruction-p-zero-stability}
\end{align}
  whereas the vector input component satisfies
\begin{equation}
    \label{eq:reconstruction-vector-estimate}
    \|\boldsymbol R_A(\boldsymbol\xi)\|_{0,A}
    +H_A\|\nabla\boldsymbol R_A(\boldsymbol\xi)\|_{0,A}
    \le
    C H_A\|\boldsymbol\xi\|_{0,A}.
\end{equation}
  The constant $C$ depends only on the polynomial degree and on the admissible aggregate geometry constants.
\end{lemmaa}

\begin{proof}
  The projection condition \eqref{eq:enhanced-reconstruction-optimality-b} implies \eqref{eq:reconstruction-p-projection} and \eqref{eq:reconstruction-zero-xi-projection}. It follows from \eqref{eq:enhanced-reconstruction-local} that
\[
    R_A(p_k)-p_k\in Z_{k+1}(A),
    \qquad
    \boldsymbol R_A(\boldsymbol\xi)\in Z_{k+1}(A).
\]
The defining equations \eqref{eq:enhanced-reconstruction-optimality-a} give, for every $z_{k+1}\in Z_{k+1}(A)$,
\[
    \begin{aligned}
      \bigl(\nabla(R_A(p_k)-p_k),\nabla z_{k+1}\bigr)_A
      &=
      -(\nabla p_k,\nabla z_{k+1})_A,\\
      \bigl(\nabla\boldsymbol R_A(\boldsymbol\xi),\nabla z_{k+1}\bigr)_A
      &=
      (\boldsymbol\xi,\nabla z_{k+1})_A.
\end{aligned}
\]
Testing with $z_{k+1}=R_A(p_k)-p_k$ and $z_{k+1}=\boldsymbol R_A(\boldsymbol\xi)$, respectively, and applying the Cauchy--Schwarz inequality yields
\[
    \|\nabla(R_A(p_k)-p_k)\|_{0,A}
    \le \|\nabla p_k\|_{0,A},
    \qquad
    \|\nabla\boldsymbol R_A(\boldsymbol\xi)\|_{0,A}
    \le \|\boldsymbol\xi\|_{0,A}.
\]
Combining these bounds with the Poincar\'e inequality \eqref{eq:agg-reconstruction-poincare} proves \eqref{eq:reconstruction-scalar-correction} and \eqref{eq:reconstruction-vector-estimate}.

Finally, the triangle inequality, \eqref{eq:reconstruction-scalar-correction}, and the polynomial inverse estimate imply
\[
    \begin{aligned}
      \|R_A(p_k)\|_{0,A}
      +H_A\|\nabla R_A(p_k)\|_{0,A}
      &\le
      \|p_k\|_{0,A}
      +H_A\|\nabla p_k\|_{0,A}\\
      &\quad
      +\|R_A(p_k)-p_k\|_{0,A}
      +H_A\|\nabla(R_A(p_k)-p_k)\|_{0,A}\\
      &\le
      C \|p_k\|_{0,A}+C H_A\|\nabla p_k\|_{0,A}\\
      &\le C\|p_k\|_{0,A}.
\end{aligned}
\]
This proves \eqref{eq:reconstruction-p-zero-stability}.
\end{proof}

\begin{lemmaa}\label{lem:enhanced-reconstruction-error}
  For every admissible aggregate $A$, every $p\in H^1(A)$, every $p_k\in\mathbb P_k(A)$, and every $\boldsymbol\xi\in [L^2(A)]^2$, we have
\begin{equation}
    \label{eq:reconstruction-error-best-approximation}
    \begin{aligned}
      &\|\mathcal R_A(p_k,\boldsymbol\xi)-p\|_{0,A}
      +H_A
       \|\nabla(\mathcal R_A(p_k,\boldsymbol\xi)-p)\|_{0,A}
      \\
      &\qquad\le C\Bigl(
        \|\Pi_A^k p-p_k\|_{0,A}
        +H_A\|\boldsymbol\xi-\nabla p\|_{0,A}
        \\
      &\hspace{5.5em}
        +\inf_{r_{k+1}\in\mathbb P_{k+1}(A)}
         \bigl\{
           \|p-r_{k+1}\|_{0,A}
           +H_A\|\nabla(p-r_{k+1})\|_{0,A}
         \bigr\}
      \Bigr).
\end{aligned}
\end{equation}
  In particular, if $p$ admits an extension in $H^{k+2}(K_A^{\mathrm{out}})$, denoted again by $p$, then
\begin{equation}
    \label{eq:reconstruction-error-estimate}
    \begin{aligned}
      &\|\mathcal R_A(p_k,\boldsymbol\xi)-p\|_{0,A}
      +H_A
       \|\nabla(\mathcal R_A(p_k,\boldsymbol\xi)-p)\|_{0,A}
      \\
      &\qquad\le C\Bigl(
        \|\Pi_A^k p-p_k\|_{0,A}
        +H_A\|\boldsymbol\xi-\nabla p\|_{0,A}
        +H_A^{k+2}|p|_{H^{k+2}(K_A^{\mathrm{out}})}
      \Bigr).
\end{aligned}
\end{equation}
  The constant $C$ depends only on $k$ and the aggregate admissibility constants.
\end{lemmaa}

\begin{proof}
  Let us fix an arbitrary $r_{k+1}\in\mathbb P_{k+1}(A)$. The defining equations \eqref{eq:enhanced-reconstruction-optimality-a}--\eqref{eq:enhanced-reconstruction-optimality-b} and uniqueness imply the polynomial reproduction property
\[
    \mathcal R_A(\Pi_A^k r_{k+1},\nabla r_{k+1})
    =
    r_{k+1}.
\]
Hence, by linearity,
\[
    \mathcal R_A(p_k,\boldsymbol\xi)-r_{k+1}
    =
    \mathcal R_A
    \bigl(
      p_k-\Pi_A^k r_{k+1},
      \boldsymbol\xi-\nabla r_{k+1}
    \bigr).
\]
Using the component estimates from Lemma~\ref{lem:enhanced-reconstruction-components} and the polynomial inverse inequality, we obtain
\[
    \begin{aligned}
      &\|\mathcal R_A(p_k,\boldsymbol\xi)-r_{k+1}\|_{0,A}
      +H_A
       \|\nabla(\mathcal R_A(p_k,\boldsymbol\xi)
               -r_{k+1})\|_{0,A}
      \\
      &\qquad\le C\Bigl(
        \|p_k-\Pi_A^k r_{k+1}\|_{0,A}
        +H_A\|\boldsymbol\xi-\nabla r_{k+1}\|_{0,A}
      \Bigr).
\end{aligned}
\]
Since $\Pi_A^k$ is an $L^2(A)$ orthogonal projection,
\[
    \begin{aligned}
      \|p_k-\Pi_A^k r_{k+1}\|_{0,A}
      &\le
      \|p_k-\Pi_A^k p\|_{0,A}
      +\|p-r_{k+1}\|_{0,A},\\
      \|\boldsymbol\xi-\nabla r_{k+1}\|_{0,A}
      &\le
      \|\boldsymbol\xi-\nabla p\|_{0,A}
      +\|\nabla(p-r_{k+1})\|_{0,A}.
\end{aligned}
\]
The triangle inequality and infimum over $r_{k+1}\in\mathbb P_{k+1}(A)$ proves \eqref{eq:reconstruction-error-best-approximation}.

Finally, polynomial approximation on the shape regular outer triangle yields
\[
    \inf_{r_{k+1}\in\mathbb P_{k+1}(A)}
    \bigl\{
      \|p-r_{k+1}\|_{0,A}
      +H_A\|\nabla(p-r_{k+1})\|_{0,A}
    \bigr\}
    \le
    C H_A^{k+2}|p|_{H^{k+2}(K_A^{\mathrm{out}})}.
\]
This proves \eqref{eq:reconstruction-error-estimate}.
\end{proof}

Let us define the enriched broken polynomial space
\begin{equation}
  \QKPlus
  :=
  \left\{
    r_{\lowH}\in L^2(\Omega):
    r_{\lowH}|_A\in\mathbb P_{k+1}(A)
    \quad\forall A\in\mathcal A_{\lowH}^{\ag}
  \right\}. \notag
\end{equation}
The global reconstruction
\[
  \mathcal R_{\lowH}:
  \DGSpace_{\lowH}^{\ag}\times [L^2(\Omega)]^2
  \longrightarrow
  \QKPlus
\]
is defined independently on each aggregate by
\begin{equation}
  \mathcal R_{\lowH}
    (p_{\lowH},\boldsymbol\xi)|_A
  :=
  \mathcal R_A\!\left(
    p_{\lowH}|_A,\boldsymbol\xi|_A
  \right),
  \qquad
  A\in\mathcal A_{\lowH}^{\ag}. \notag
\end{equation}
Consistently with the local notation, set
\begin{equation}
  R_{\lowH}(p_{\lowH})
  :=\mathcal R_{\lowH}(p_{\lowH},\mathbf0),
  \qquad
  \boldsymbol R_{\lowH}(\boldsymbol\xi)
  :=\mathcal R_{\lowH}(0,\boldsymbol\xi). \notag
\end{equation}

Denote by $\PiQ:L^2(\Omega)\to \DGSpace_{\lowH}^{\ag}$ the $L^2(\Omega)$ orthogonal projection satisfying
\[
  (\PiQ \, p)|_A
  =
  \Pi_A^k(p|_A)
  \qquad
  \forall A\in\mathcal A_{\lowH}^{\ag}.
\]
The global reconstruction is linear and locally moment preserving, so
\[
  \begin{aligned}
    \mathcal R_{\lowH}
      (p_{\lowH},\boldsymbol\xi)
    &=
    R_{\lowH}(p_{\lowH})
    +\boldsymbol R_{\lowH}(\boldsymbol\xi),
    \\
    \PiQ
    \mathcal R_{\lowH}
      (p_{\lowH},\boldsymbol\xi)
    &=
    p_{\lowH}.
\end{aligned}
\]

We further present a global reconstruction error estimate based on Lemma \ref{lem:enhanced-reconstruction-error}. 
\begin{lemmaa}\label{lem:enhanced-reconstruction-global} Assume the aggregate admissibility assumptions (G1)--(G4) hold, and let $p\in H^{k+2}(\Omega)$. For all $p_{\lowH}\in \DGSpace_{\lowH}^{\ag}$ and $\boldsymbol w_{\lowH} \in L^2(\Omega)^2$, define
\[
    p_{\lowH}^{\star}
    :=
    \mathcal R_{\lowH}
      (p_{\lowH},\boldsymbol w_{\lowH}).
\]
  Then
\begin{equation}
    \label{eq:global-reconstruction-error-quasiuniform}
    \begin{aligned}
      &\|p_{\lowH}^{\star}-p\|_{0}
      +H\|\nabla_{\lowH}(p_{\lowH}^{\star}-p)\|_{0}
      \\
      &\qquad\le C\Biggl(
        \|\PiQ p - p_{\lowH}\|_{0}
        +H\|\boldsymbol w_{\lowH}-\nabla p\|_{0}
        +H^{k+2} |p|_{k+2}
      \Biggr).
\end{aligned}
\end{equation}
  The constant $C$ depends only on the polynomial degree and the aggregate admissibility constants.
\end{lemmaa}

\subsubsection{Bilinear form}
For each interior virtual edge $\widetilde e$, let $(A^+,A^-)$ denote the prescribed ordering of its two adjacent aggregates.  Let $\ntilde_e$ be the outward normal of $A^+$. Writing $\vH^\pm:=\vH|_{A^\pm}$ and $\qH^\pm:=\qH|_{A^\pm}$, we define the normal jump by
\[
\jump{\mathbf{v}_{\lowH}\cdot \ntilde}_{\widetilde e}
:=
\mathbf{v}_{\lowH}^+\cdot \ntilde_{A^+}
+
\mathbf{v}_{\lowH}^-\cdot \ntilde_{A^-}, 
\]
and define the scalar average by
\[
\average{\qH} = \frac1{2} (\qH^+ + \qH^-). 
\]

Unless otherwise specified, we use the notation
\[
  \langle \phi,\psi\rangle
  :=
  \sum_{\widetilde e\in\mathcal E_{\lowH}^{\ag,\circ}}
  \langle \phi,\psi\rangle_{\widetilde e}
  \vspace{-12pt}
\]
for the sum of the $L^2$ inner products over all interior
virtual edges.

Following the reconstructed aggregate coupling, we define
\begin{align*}
  {\widetilde b}_{\lowH}(\mathbf v_{\lowH}; q_{\lowH}, \mathbf w_{\lowH})
:= & \,\,
 (\nabla_{\lowH} \cdot \mathbf v_{\lowH},\mathcal R_{\lowH}(q_{\lowH}, -\mathbf w_{\lowH}) )_\Omega
 -
\big\langle
  \jump{\mathbf v_{\lowH}\cdot \ntilde},
  \average{\mathcal R_{\lowH}(q_{\lowH}, -\mathbf w_{\lowH})}
  \big\rangle,
\end{align*}
For a fixed constant $\eta>0$, define the penalty form
\begin{equation}
s_{\lowH}(\mathbf{u}_{\lowH},\mathbf{v}_{\lowH})
:=
\eta H
 \big\langle
 \jump{\mathbf{u}_{\lowH}\cdot \ntilde}
 \jump{\mathbf{v}_{\lowH}\cdot \ntilde}
 \big\rangle. \notag
\end{equation}
The aggregated mixed bilinear form is then
\begin{equation}
  \begin{aligned}
    \mathcal{B}_{\lowH}^{\ag}
    \big((\mathbf{u}_{\lowH},p_{\lowH}),(\mathbf{v}_{\lowH},q_{\lowH})\big)
    :={}&
          (\mathbf{u}_{\lowH}, \mathbf{v}_{\lowH})
          -
           {\widetilde b}_{\lowH}(\mathbf u_{\lowH} ; q_{\lowH}, \mathbf{v}_{\lowH})      
    \\
        &-
          {\widetilde b}_{\lowH}(\mathbf v_{\lowH}; p_{\lowH}, \mathbf{u}_{\lowH}) 
          +
          s_{\lowH}(\mathbf{u}_{\lowH},\mathbf{v}_{\lowH}).
\end{aligned}
\notag
\end{equation}
Then with
\[
\mathcal{F}_{\lowH}^{\ag}( \mathbf{v}_{\lowH},q_{\lowH})
:=
- (f,q_{\lowH})_\Omega
-
\langle g_D,\mathbf{v}_{\lowH}\cdot \ntilde\rangle_{\partial\Omega},
\]
the aggregated mixed finite element method is: find $(\mathbf{u}_{\lowH},p_{\lowH})\in \HdivSpace_{\lowH}^{\ag}\times \DGSpace_{\lowH}^{\ag}$ such that
\begin{equation}
\label{eq:coarse-problem}
\mathcal{B}_{\lowH}^{\ag}
\big((\mathbf{u}_{\lowH},p_{\lowH}),(\mathbf{v}_{\lowH},q_{\lowH})\big)
=
\mathcal{F}_{\lowH}^{\ag}(\mathbf{v}_{\lowH},q_{\lowH}),
\qquad
\forall (\mathbf{v}_{\lowH},q_{\lowH})\in
\HdivSpace_{\lowH}^{\ag}\times \DGSpace_{\lowH}^{\ag}.
\end{equation}

Now we present the system of equations in a more detailed form. For $\boldsymbol v_{\lowH}\in\HdivSpace_{\lowH}^{\ag}$ and $q_{\lowH}\in\DGSpace_{\lowH}^{\ag}$, we define
\begin{equation}
  \label{eq:bH}
  b_{\lowH}(\boldsymbol v_{\lowH},q_{\lowH})
  :=
  (\nabla_{\lowH}\!\cdot\boldsymbol v_{\lowH},q_{\lowH})
  -
  \big\langle
    \jump{\boldsymbol v_{\lowH}\cdot\ntilde},
    \average{R_{\lowH}q_{\lowH}}
  \big\rangle.
\end{equation}
The linearity and orthogonality properties of the reconstruction operator yield
\begin{equation}
  b_{\lowH}(\boldsymbol v_{\lowH},q_{\lowH})
  =
  \widetilde b_{\lowH}(\boldsymbol v_{\lowH}; q_{\lowH},\boldsymbol 0). \notag
\end{equation}
By the finite dimensional Riesz representation theorem, $b_{\lowH}$ defines a unique linear discrete divergence operator $\operatorname{div}_{\lowH}: \HdivSpace_{\lowH}^{\ag}\to\DGSpace_{\lowH}^{\ag}$ satisfying
\begin{equation}
  \label{eq:divH-definition}
  (\operatorname{div}_{\lowH}\boldsymbol v_{\lowH},q_{\lowH})_\Omega
  =
  b_{\lowH}(\boldsymbol v_{\lowH},q_{\lowH})
  \qquad
  \forall q_{\lowH}\in\DGSpace_{\lowH}^{\ag}.
\end{equation}
We extend $b_{\lowH}$ in its first argument to $\HdivSpace_{\lowH}^{\ag}+H(\operatorname{div};\Omega)$ by linearity, setting
\[
  b_{\lowH}(\boldsymbol\tau,q_{\lowH})
  := (\nabla\!\cdot\boldsymbol\tau,q_{\lowH})_\Omega,
  \qquad
  \forall\boldsymbol\tau\in H(\operatorname{div};\Omega),
  \quad \forall q_{\lowH}\in\DGSpace_{\lowH}^{\ag}.
\]
Accordingly, we extend $\operatorname{div}_{\lowH}$ to the same sum space through \eqref{eq:divH-definition}, retaining the same notation. In particular,
\[
  \operatorname{div}_{\lowH}\boldsymbol\tau
  = \PiQ(\nabla\!\cdot\boldsymbol\tau),
  \qquad
  \forall\boldsymbol\tau\in H(\operatorname{div};\Omega).
\]

We further define
\begin{align*}
  a_{\lowH}(\uH, \vH) := & 
  (\uH, \vH) 
   + \eta H \big\langle \jump{\uH\cdot\ntilde}, 
  \jump{\vH\cdot\ntilde}       \big\rangle \nonumber \\
  & 
  + \big\langle \average{\Ru(-\uH)}, 
    \jump{\vH\cdot\ntilde} \big\rangle
  + \big\langle \jump{\uH\cdot\ntilde}, 
  \average{\Ru(-\vH)} \big\rangle, \notag
\end{align*}
together with \eqref{eq:bH}, we reorganize the equation \eqref{eq:coarse-problem} for testing functions $\mathbf{v}_{\lowH} \in \HdivSpace_{\lowH}^{\ag}$ and $q_{\lowH} \in  \DGSpace_{\lowH}^{\ag}$ separately:
\begin{alignat}{4}
  &a_{\lowH}(\uH, \vH) 
  &{}-{}& b_{\lowH}(\vH, \pH) 
  &{}={}& \langle  -g_D, \vH\cdot\ntilde  \rangle_{\partial \Omega},   \qquad &\forall \mathbf{v}_{\lowH} \in \HdivSpace_{\lowH}^{\ag}, 
            \notag \\
  &-b_{\lowH}(\uH, \qH) 
  &     & 
  &{}={}& (-f,\qH), 
                \qquad &\forall q_{\lowH} \in \DGSpace_{\lowH}^{\ag}, \notag
\end{alignat}
or equivalently, for all $\mathbf{v}_{\lowH} \in \HdivSpace_{\lowH}^{\ag}$ and $q_{\lowH} \in \DGSpace_{\lowH}^{\ag}$,
\begin{alignat}{2}
  (\uH, \vH) 
   + H \big\langle \jump{\uH\cdot\ntilde}, 
  \jump{\vH\cdot\ntilde}       \big\rangle 
  + \big\langle\, \jump{\uH \cdot \ntilde}, 
    \average{\Ru(-\vH)} \big\rangle  \notag \\
  -   \,(p_{\lowH}, \nabla_{\lowH}\!\cdot \vH)
  + 
    \big\langle\, 
    \average{{\mathcal R}_{\lowH}(\pH, -\uH) }, 
    \jump{\vH \cdot \ntilde} 
  \big\rangle 
                                  &= \langle  -g_D, \vH\cdot\ntilde  \rangle_{\partial \Omega}, 
                                      \label{eq:uHvH_detail}  \\
   -  \,(\nabla_{\lowH}\!\cdot \uH, \qH)
  + 
    \big\langle\, 
    \jump{\uH \cdot \ntilde}, 
    \average{R_{\lowH} \qH} 
    \big\rangle &= (-f, \qH). 
                                            \label{eq:divuH_detail}
\end{alignat}

\begin{rem}[Local conservation]
  For each aggregate $A$, testing \eqref{eq:divuH_detail} with $\qH=\chi_A$, where $\chi_A$ is the characteristic function of $A$, and using $\Rp\chi_A=\chi_A$ yields the \textit{local conservation} identity on $A$
\begin{equation}
    \sum_{\widetilde e \,\in\, \mathcal E(A) \,\cap\, \mathcal E_{\lowH}^{\ag,\circ} }
    \int_{\widetilde e}
    \average{\uH\cdot\ntilde_{A}}\,\mathrm ds
    +
    \sum_{\widetilde e \,\in\, \mathcal E(A) \,\cap\, \mathcal E_{\lowH}^{\ag,\partial} }
    \int_{\widetilde e}
    \uH\cdot\ntilde_{A} \,\mathrm ds
    =
    \int_A f\,\mathrm d\boldsymbol x. \notag
\end{equation}
\end{rem}

\section{Stability and convergence}

\label{sec:stability-convergence}

In this section, we introduce the interpolation operator for the aggregated RT space, establish the well posedness of the discrete problem, construct a commuting operator, and derive convergence and superconvergence estimates.

The rest of the paper uses the following norms. We use the \(H^1\) seminorm
\[
  |v|_1
  :=
  \left(
    \sum_{A\in\mathcal A_{\lowH}^{\ag}}
    \|\nabla v\|_{0,A}^2
  \right)^{1/2},
\]
where the gradient is understood aggregatewise. Note that this is a broken seminorm. If \(v\in H^1(\Omega)\), it coincides with the usual seminorm \(|v|_{H^1(\Omega)}\). For a quantity \(\mu\) defined on the interior virtual edges, we write
\[
  \|\mu\|_{0,\mathcal E_{\lowH}^{\mathrm{ag},\circ}}
  :=
  \left(
    \sum_{\widetilde e\in\mathcal E_{\lowH}^{\mathrm{ag},\circ}}
    \|\mu\|_{0,\widetilde e}^2
  \right)^{1/2}.
\]
For a piecewise \(H^1\) vector field \(\boldsymbol v\), define
\begin{equation}
  \|\boldsymbol v\|_{0,J}^2
  :=
  \|\boldsymbol v\|_{0}^2
  +
  H\,
  \bigl\|
    [\![\boldsymbol v\cdot\ntilde]\!]
  \bigr\|_{0,\mathcal E_{\lowH}^{\mathrm{ag},\circ}}^2 . \notag
\end{equation}
For \(\boldsymbol v_{\lowH}\in\HdivSpace_{\lowH}^{\ag}\), define
\begin{equation}
  \|\boldsymbol v_{\lowH}\|_{\mathrm{div},H}^2
  :=
  \|\boldsymbol v_{\lowH}\|_{0,J}^2
  +
  \|\operatorname{div}_{\lowH}\boldsymbol v_{\lowH}\|_{0}^2, \notag
\end{equation}
where the discrete divergence operator \(\operatorname{div}_{\lowH}\) is defined by \eqref{eq:divH-definition}.

\subsection{Aggregated Raviart--Thomas interpolation}
\label{subsec:interpolation}

The stable unisolvence established in Theorem~\ref{thm:agg-rtk-stable-unisolvence} defines a canonical interpolation operator. For $\boldsymbol\tau\in H^1(\Omega)^2$, set
\[
  (\IH\boldsymbol\tau)|_A
  :=\mathcal I_A\boldsymbol\tau
  \in\mathrm{RT}_k(A),
\]
where $\mathcal I_A\boldsymbol\tau$ is the unique polynomial satisfying
\begin{align}
  \mathsf D_{\widetilde e,j}^{\mathrm{RT}}
  (\mathcal I_A\boldsymbol\tau)
  &=
  \mathsf D_{\widetilde e,j}^{\mathrm{RT}}
  (\boldsymbol\tau),
  &&
  \widetilde e\in\mathcal E(A),\quad
  j=1,\ldots,k+1,
  \label{eq:interpolation-edge-moments}
  \\
  \mathsf D_{A,j}^{\mathrm{RT}}
  (\mathcal I_A\boldsymbol\tau)
  &=
  \mathsf D_{A,j}^{\mathrm{RT}}
  (\boldsymbol\tau),
  &&
  j=1,\ldots,N_c^{\mathrm{RT}}.
  \label{eq:interpolation-cell-moments}
\end{align}
The cell conditions are absent when $k=0$. The operator $\mathcal I_A$ is linear and reproduces $\mathrm{RT}_k(A)$, and hence $[\mathbb P_k(A)]^2$. Moreover, the edge conditions ensure continuity of the moments of the normal flux across interior virtual edges.

\begin{lemmaa}\label{lem:agg-rt-interpolation-stability} Suppose that the admissibility assumptions (G1)--(G4) hold and that \(\delta_{\lowH}\) satisfies the unisolvence assumption \eqref{eq:assumption_unisolve}.
Then the interpolation operator $\IH$ satisfies
\begin{align}
    \|\IH\boldsymbol\tau\|_{0,J}
    &\le
    C\bigl(
      \|\boldsymbol\tau\|_{0}
      +H|\boldsymbol\tau|_{1}
    \bigr),
    \label{eq:interpolation-L2-stability}
    \\
    \|\divH\IH\boldsymbol\tau\|_{0}
    &\le
    C|\boldsymbol\tau|_{1}
    \label{eq:interpolation-discrete-div-stability}
\end{align}
  for all $\boldsymbol\tau\in H^1(\Omega)^2$. In particular, we have
\begin{equation}
    \label{eq:interpolation-Hdiv-stability}
    \|\IH\boldsymbol\tau\|_{\mathrm{div},H}
    \le C |\boldsymbol\tau |_1.
\end{equation}
The constant $C$ may depend on $k$, the choice of test bases, and the uniform geometric constants, but is independent of $h$, $H$.
\end{lemmaa}

\begin{proof}
By the definitions of the degrees of freedom \eqref{eq:edge-dof}--\eqref{eq:cell-dof} and the scaled trace inequality \eqref{eq:normal-trace-H1},
\[
    \|\mathcal D_A^{\mathrm{RT}}
      (\boldsymbol\tau)\|_{\ell^2}
    \le
    C\left(
      H^{-1}\|\boldsymbol\tau\|_{0,K_A^{\mathrm{out}}}
      +|\boldsymbol\tau|_{H^1(K_A^{\mathrm{out}})}
    \right).
\]
Therefore, stable unisolvence \eqref{eq:agg-rtk-stable-unisolvence}, interpolation of the degrees of freedom \eqref{eq:interpolation-edge-moments}--\eqref{eq:interpolation-cell-moments}, and polynomial norm equivalence \eqref{eq:polynomial-extension-A} give
\begin{equation}
    \label{eq:local-L2-stability}
    \begin{aligned}
      \|\mathcal I_A\boldsymbol\tau\|_{0,K_A^{\mathrm{out}}}
      &\lesssim
        \|\mathcal I_A\boldsymbol\tau\|_{0,A}
        \lesssim
        H\|\mathcal D_A^{\mathrm{RT}}
        (\mathcal I_A \boldsymbol\tau)\|_{\ell^2}
      \\
      & =
      H\|\mathcal D_A^{\mathrm{RT}}
        (\boldsymbol\tau)\|_{\ell^2}
      \lesssim
      \left(
        \|\boldsymbol\tau\|_{0,K_A^{\mathrm{out}}}
        +H|\boldsymbol\tau|_{H^1(K_A^{\mathrm{out}})}
      \right).
\end{aligned}
\end{equation}
Applying the polynomial trace inequality \eqref{eq:normal-trace} directly to the interpolant yields
\[
    H\,
    \bigl\|
    [\![\boldsymbol \IH\boldsymbol\tau \cdot\ntilde]\!]
    \bigr\|_{0,\mathcal E_{\lowH}^{\mathrm{ag},\circ}}^2 
    \le
    C\sum_{A\in\mathcal A_{\lowH}^{\ag}}
    \|\mathcal I_A\boldsymbol\tau\|_{0,A}^2,
\]
which, together with \eqref{eq:local-L2-stability}, proves \eqref{eq:interpolation-L2-stability}.

To estimate the discrete divergence, we first derive a bound on the jump of the interpolant. Let $\boldsymbol c_A$ denote the mean of $\boldsymbol\tau$ over $K_A^{\mathrm{out}}$. Since $\mathcal I_A\boldsymbol c_A=\boldsymbol c_A$, the polynomial inverse estimate, \eqref{eq:local-L2-stability}, and the scaled Poincar\'e inequality on $K_A^{\mathrm{out}}$ imply
\begin{equation}
    \label{eq:local-H1-stability}
    \begin{aligned}
      |\mathcal I_A\boldsymbol\tau|_{H^1(K_A^{\mathrm{out}})}
      &\le
      CH^{-1}
      \|\mathcal I_A(\boldsymbol\tau-\boldsymbol c_A)\|
        _{0,K_A^{\mathrm{out}}}
      \\
      &\le
      C\left(
        H^{-1}\|\boldsymbol\tau-\boldsymbol c_A\|
          _{0,K_A^{\mathrm{out}}}
        +|\boldsymbol\tau|_{H^1(K_A^{\mathrm{out}})}
      \right)
      \\
      &\le
      C|\boldsymbol\tau|_{H^1(K_A^{\mathrm{out}})}.
\end{aligned}
\end{equation}
Moreover, the identity
\[
    \boldsymbol\tau-\mathcal I_A\boldsymbol\tau
    =
    (\boldsymbol\tau-\boldsymbol c_A)
    -
    \mathcal I_A(\boldsymbol\tau-\boldsymbol c_A),
\]
together with \eqref{eq:local-L2-stability} and the scaled Poincar\'e inequality, gives
\[
    \|\boldsymbol\tau-\mathcal I_A\boldsymbol\tau\|
      _{0,K_A^{\mathrm{out}}}
    \le
    CH|\boldsymbol\tau|_{H^1(K_A^{\mathrm{out}})}.
\]
Combining this estimate with \eqref{eq:local-H1-stability} and the triangle inequality yields
\begin{equation}
    \label{eq:local-H1-error}
    \begin{aligned}
      \|\boldsymbol\tau-\mathcal I_A\boldsymbol\tau\|
        _{0,K_A^{\mathrm{out}}}
      +
      H|\boldsymbol\tau-\mathcal I_A\boldsymbol\tau|
        _{H^1(K_A^{\mathrm{out}})}
      \le
      CH|\boldsymbol\tau|_{H^1(K_A^{\mathrm{out}})}.
\end{aligned}
\end{equation}

  Let $\widetilde e$ be an interior virtual edge of $A^+$ and $A^-$. Since $\boldsymbol\tau$ has a single valued trace,
\[
    \jump{\IH\boldsymbol\tau\cdot\ntilde}
    =
    \jump{(\IH\boldsymbol\tau-\boldsymbol\tau)\cdot\ntilde}.
\]
  Applying the scaled trace inequality \eqref{eq:normal-trace-H1} again to the local interpolation errors and using \eqref{eq:local-H1-error}, we obtain
\[
    \|\jump{\IH\boldsymbol\tau\cdot\ntilde}\|
      _{0,\widetilde e}^2
    \le
    CH\sum_{\pm}
    |\boldsymbol\tau|_{H^1(K_{A^\pm}^{\mathrm{out}})}^2.
\]
Summing over the interior virtual edges and using bounded overlap, we deduce the bound on the jump of the interpolant
\begin{equation}
    \label{eq:interpolation-jump-stability}
    \|\jump{\IH\boldsymbol\tau\cdot\ntilde}\|
      _{0, \mathcal E_{\lowH}^{\ag,\circ}}^2
    \le
    C H|\boldsymbol\tau|_{1}^2.
\end{equation}

The local $L^2$ stability of $R_A$ and the polynomial trace inequality \eqref{eq:normal-trace} imply
\begin{equation}
    \|\average{R_{\lowH}q_{\lowH}}\|_{0, \mathcal E_{\lowH}^{\ag,\circ}}^2
    \le
    CH^{-1}\|q_{\lowH}\|_{0}^2.
    \label{eq:qH_on_Eh}
\end{equation}
Consequently, by the definition of $\divH$ and the Cauchy--Schwarz inequality, we have
\begin{equation}
    \label{eq:discrete-div-bound}
    \begin{aligned}
      \|\divH\boldsymbol v_{\lowH}\|_{0}
      &\le
      C\left(
        \|\nabla_{\lowH}\cdot\boldsymbol v_{\lowH}\|_{0}
        +H^{-1/2}
          \|\jump{\boldsymbol v_{\lowH}\cdot\ntilde}\|
            _{0, \mathcal E_{\lowH}^{\ag,\circ}}
      \right).
\end{aligned}
\end{equation}
Let $\boldsymbol v_{\lowH}=\IH\boldsymbol\tau$ in \eqref{eq:discrete-div-bound}, then using \eqref{eq:local-H1-stability} and \eqref{eq:interpolation-jump-stability}, we prove \eqref{eq:interpolation-discrete-div-stability}. The combination of the two stability estimates \eqref{eq:interpolation-L2-stability} and \eqref{eq:interpolation-discrete-div-stability} leads to \eqref{eq:interpolation-Hdiv-stability}.
\end{proof}

\begin{lemmaa}\label{lem:agg-rt-interpolation-approximation} Under the assumptions of Lemma~\ref{lem:agg-rt-interpolation-stability}, the interpolation operator $\IH$ satisfies
\begin{equation}
    \label{eq:interpolation-L2-error}
    \|\boldsymbol\tau-\IH\boldsymbol\tau\|_{0,J}
    \le
    CH^{k+1}|\boldsymbol\tau|_{H^{k+1}(\Omega)}
\end{equation}
for every $\boldsymbol\tau\in H^{k+1}(\Omega)^2$. Note that the constant $C$ is independent of $h$ and $H$.
\end{lemmaa}

\begin{proof}
On each outer triangle $K_A^{\mathrm{out}}$, choose $\boldsymbol p_A\in[\mathbb P_k(K_A^{\mathrm{out}})]^2$ such that
\[
    \|\boldsymbol\tau-\boldsymbol p_A\|
      _{0,K_A^{\mathrm{out}}}
    +
    H|\boldsymbol\tau-\boldsymbol p_A|
      _{H^1(K_A^{\mathrm{out}})}
    \le
    CH^{k+1}
    |\boldsymbol\tau|_{H^{k+1}(K_A^{\mathrm{out}})}.
\]
Since $\mathcal I_A\boldsymbol p_A=\boldsymbol p_A$,
\[
    \boldsymbol\tau-\mathcal I_A\boldsymbol\tau
    =
    (\boldsymbol\tau-\boldsymbol p_A)
    -
    \mathcal I_A(\boldsymbol\tau-\boldsymbol p_A).
\]
Applying \eqref{eq:local-L2-stability} and \eqref{eq:local-H1-stability} to $\boldsymbol\tau-\boldsymbol p_A$ therefore yields
\begin{equation}
    \label{eq:local-approximation}
    \begin{aligned}
      &\|\boldsymbol\tau-\mathcal I_A\boldsymbol\tau\|
        _{0,K_A^{\mathrm{out}}}
      +
      H|\boldsymbol\tau-\mathcal I_A\boldsymbol\tau|
        _{H^1(K_A^{\mathrm{out}})}
      \\
      &\qquad\le
      CH^{k+1}
      |\boldsymbol\tau|_{H^{k+1}(K_A^{\mathrm{out}})}.
\end{aligned}
\end{equation}
The scaled trace inequality \eqref{eq:normal-trace-H1} then gives, for every $\widetilde e\in\mathcal E(A)$,
\begin{equation}
    \label{eq:error_Ih_edge}
    \|(\boldsymbol\tau-\mathcal I_A\boldsymbol\tau)
    \cdot\ntilde\|_{0,\widetilde e}
    \le
    CH^{k+1/2}
    |\boldsymbol\tau|_{H^{k+1}(K_A^{\mathrm{out}})}.
\end{equation}
  Summing over the interior virtual edges yields
\begin{equation}
    \label{eq:jump-approximation}
    \begin{aligned}
      H\sum_{\widetilde e\in\mathcal E_{\lowH}^{\ag,\circ}}
      \|\jump{(\boldsymbol\tau-\IH\boldsymbol\tau)
        \cdot\ntilde}\|_{0,\widetilde e}^2
      &\le
      CH^{2k+2}
      \sum_{A\in\mathcal A_{\lowH}^{\ag}}
      |\boldsymbol\tau|_{H^{k+1}(K_A^{\mathrm{out}})}^2
      \\
      &\le
      CH^{2k+2}
      |\boldsymbol\tau|_{H^{k+1}(\Omega)}^2.
\end{aligned}
\end{equation}
Combining the volume estimate \eqref{eq:local-approximation} and the jump estimate \eqref{eq:jump-approximation} proves \eqref{eq:interpolation-L2-error}.
\end{proof}

\subsection{Aggregate grid well posedness}
\label{subsec:stability}

The well posedness of the aggregate mixed problem \eqref{eq:coarse-problem} is proved as follows.

\begin{thm}\label{thm:aggregate-well-posed}
  Under the admissibility assumptions (G1)--(G4) and the unisolvence condition \eqref{eq:assumption_unisolve}, there exists a dimensionless threshold $\delta_{\mathrm{stab}}>0$ such that if $\delta_{\lowH}$ further satisfies
\begin{equation}
    \label{eq:assumption_infsup}
    \delta_{\lowH}\le \delta_{\mathrm{stab}},
\end{equation}
  then
\begin{equation}
    \label{eq:infsup}
    \sup_{0\ne\mathbf v_{\lowH}\in\HdivSpace_{\lowH}^{\ag}}
    \frac{
      b_{\lowH}(\mathbf v_{\lowH},q_{\lowH})
    }{
      \|\mathbf v_{\lowH}\|_{\operatorname{div},H}
    }
    \ge
    \beta\|q_{\lowH}\|_{0},
\end{equation}
  where $\beta$ is a constant independent of $h$ and $H$. Moreover, the aggregate mixed problem \eqref{eq:coarse-problem} is uniquely solvable and uniformly stable. \end{thm}

\begin{proof}
  We begin with the inf--sup condition for the pressure.

Let $q_{\lowH}\in\DGSpace_{\lowH}^{\ag}$ be an arbitrary function. Let us choose $\boldsymbol w\in H^1(\Omega)^2$ such that
\[
    \nabla\!\cdot\boldsymbol w=q_{\lowH},
    \qquad
    \|\boldsymbol w\|_{1}
    \le C_{\rm lift}\|q_{\lowH}\|_{0},
\]
and set
\[
    \boldsymbol v_{\lowH}:=\mathcal I_{\lowH}\boldsymbol w.
\]
Then, by the interpolation stability, we have
\begin{equation}
    \label{eq:vh_qh}
    \|\boldsymbol v_{\lowH}\|_{\operatorname{div},H}
    \le C_{\rm I} \|\boldsymbol w\|_{1}
  \le C_{\rm I} C_{\rm lift}\|q_{\lowH}\|_{0}.
\end{equation}

  Let $q_A=q_{\lowH}|_A$ and $\boldsymbol e_A=\mathcal I_A\boldsymbol w-\boldsymbol w$. The cell moments and virtual edge flux moments imply
\[
    \begin{aligned}
      &\bigl(
        \nabla_{\lowH}\!\cdot\boldsymbol v_{\lowH}
        -\nabla\!\cdot\boldsymbol w,
        q_{\lowH}
        \bigr)_\Omega
      \\
      &\qquad
        =
        \sum_{A\in\mathcal A_{\lowH}^{\ag}}
        \sum_{\widetilde e\subset \mathcal E(A)}
        \left\langle
        \boldsymbol e_A\cdot\ntilde_{e},\,
        q_A-q_A\circ\pi_e
        \right\rangle_{\widetilde e}.
\end{aligned}
\]
From \eqref{eq:error_Ih_edge}, we have
\[
    \|\boldsymbol e_A\|_{0,\widetilde e}
    \le C H^{1/2}|\boldsymbol w|_{1,K_A^{\rm out}}.
\]
Moreover, using \(\lvert \boldsymbol x-\pi_e(\boldsymbol x)\rvert \lesssim \delta_{e}H\) and the polynomial inverse trace estimate, we have
\begin{equation*}
    \|q_A-q_A\circ\pi_e\|_{0,\widetilde e}
    \le
    C\delta_{e}H^{-1/2}\|q_A\|_{0,A}.
\end{equation*}
Therefore we obtain
\begin{equation}
    \label{eq:infsup-volume-consistency}
    \left|
      \bigl(
      \nabla_{\lowH}\!\cdot\boldsymbol v_{\lowH}
      -\nabla\!\cdot\boldsymbol w,
      q_{\lowH}
      \bigr)_\Omega
    \right|
    \le
    C_1 \delta_{\lowH}
    \|\boldsymbol w\|_{1}
    \|q_{\lowH}\|_{0}.
\end{equation}

  For each interior virtual edge $\widetilde e$ shared by $A^+$ and $A^-$, set $ D_{\widetilde e} :=K_{A^+}^{\rm out}\cup K_{A^-}^{\rm out}, $ $\omega_{\widetilde e}:=A^+\cup A^-$, and define the common constant vector
\[
    \boldsymbol c_e
    :=\frac{1}{|D_{\widetilde e}|}
    \int_{D_{\widetilde e}}\boldsymbol w\,\mathrm dx.
\]
Since $\boldsymbol v_{\lowH}=\IH\boldsymbol w$ and $\IH$ reproduces constant vectors, the local interpolation stability estimate and the scaled Poincar\'e inequality give
\begin{equation}
    \label{eq:ag-rt-vh-ce}
    \begin{aligned}
      \|\boldsymbol v_{\lowH}
      -\boldsymbol c_e\|_{0,\omega_{\widetilde e}}
      &=
        \|\IH(\boldsymbol w-\boldsymbol c_e)
        \|_{0,\omega_{\widetilde e}}
      \\
      &\le
        C\bigl(
        \|\boldsymbol w-\boldsymbol c_e\|_{0,D_{\widetilde e}}
        +H|\boldsymbol w|_{1,D_{\widetilde e}}
        \bigr)
      \\
      &\le
        CH|\boldsymbol w|_{1,D_{\widetilde e}}.
\end{aligned}
\end{equation}
Subtracting the same constant vector on both aggregates leaves the normal flux jump unchanged,
\[
    [\![
    (\boldsymbol v_{\lowH}-\boldsymbol c_e)
    \cdot\ntilde
    ]\!]
    =
    [\![
    \boldsymbol v_{\lowH}
    \cdot\ntilde
    ]\!].
\]
Applying Lemma~\ref{lem:ag-rt-flux-jump-pairing} to $\boldsymbol v_{\lowH}-\boldsymbol c_e$, with $p_{k+1}=R_{A^\pm}(q_{A^\pm},\mathbf0)$ on each side, and using the reconstruction stability and \eqref{eq:ag-rt-vh-ce}, we obtain
\[
    \begin{aligned}
      &\left|
        \left\langle
        [\![\boldsymbol v_{\lowH}
        \cdot\ntilde]\!],
        \{\!\{R_{\lowH}q_{\lowH}\}\!\}
        \right\rangle_{\widetilde e}
        \right|
      \\
      &\qquad\le
        C\frac{\delta_{e}}{H}
        \|\boldsymbol v_{\lowH}
        -\boldsymbol c_e\|_{0,\omega_{\widetilde e}}
        \left(
        \|q_{A^+}\|_{0,A^+}
        +
        \|q_{A^-}\|_{0,A^-}
        \right)
      \\
      &\qquad\le
        C\delta_{e}
        |\boldsymbol w|_{1,D_{\widetilde e}}
        \left(
        \|q_{A^+}\|_{0,A^+}
        +
        \|q_{A^-}\|_{0,A^-}
        \right).
\end{aligned}
\]
Summing over the interior virtual edges, and with the bounded overlap of the patches $D_{\widetilde e}$, we obtain
\begin{equation}
    \label{eq:infsup-jump-consistency}
    \big|
      \left\langle
        [\![\boldsymbol v_{\lowH}
        \cdot\ntilde]\!],
        \{\!\{R_{\lowH}q_{\lowH}\}\!\}
      \big\rangle
    \right|
    \le
    C_2 \delta_{\lowH}
    \|\boldsymbol w\|_{1}
    \|q_{\lowH}\|_{0}.
\end{equation}

Combining \eqref{eq:infsup-volume-consistency}, \eqref{eq:infsup-jump-consistency}, and $\nabla\!\cdot\boldsymbol w=q_{\lowH}$, we obtain
\begin{align*}
    b_{\lowH}(\boldsymbol v_{\lowH},q_{\lowH})
    &= 
      (\nabla_{\lowH}\!\cdot\boldsymbol v_{\lowH} - \nabla\!\cdot \boldsymbol w, q_{\lowH})
      + (\nabla\!\cdot\boldsymbol w, q_{\lowH})
      -
      \sum_{\widetilde e\in\mathcal E_{\lowH}^{\ag,\circ}}
      \left\langle
      \jump{\boldsymbol v_{\lowH}\cdot\ntilde},
      \average{R_{\lowH}q_{\lowH}}
      \right\rangle_{\widetilde e},
      \\
    &\ge
    \left(
    1 - (C_1+C_2) C_{\rm lift}\delta_{\lowH}
    \right)
    \|q_{\lowH}\|_{0}^2.
\end{align*}
Hence, for $\delta_{\lowH} \le \big(2 (C_1+C_2) C_{\rm lift} \big)^{-1}$,
\[
    b_{\lowH}(\boldsymbol v_{\lowH},q_{\lowH})
    \ge
    \frac12\|q_{\lowH}\|_{0}^2.
\]
Therefore, with \eqref{eq:vh_qh}, we have
\[
    \sup_{\boldsymbol v_{\lowH}\in\HdivSpace_{\lowH}^{\ag}}
    \frac{
      b_{\lowH}(\boldsymbol v_{\lowH},q_{\lowH})
    }{
      \|\boldsymbol v_{\lowH}\|_{\operatorname{div},H}
    }
    \ge
    \frac{1}{2 C_{\rm I} C_{\rm lift}}
    \|q_{\lowH}\|_{0}.
\]
This proves the uniform pressure inf--sup condition.

The definition of the discrete divergence implies that
\[
    \left|
      b_{\lowH}(\boldsymbol v_{\lowH},q_{\lowH})
    \right|
    \le
    \|\operatorname{div}_{\lowH}\boldsymbol v_{\lowH}\|_{0}
    \|q_{\lowH}\|_{0}
    \le
    \|\boldsymbol v_{\lowH}\|_{\operatorname{div},H}
    \|q_{\lowH}\|_{0}.
\]
  Thus the bilinear form $b_{\lowH}$ is continuous on $\HdivSpace_{\lowH}^{\ag}\times\DGSpace_{\lowH}^{\ag}$. Using Lemma~\ref{lem:ag-rt-flux-jump-pairing} and the vector input reconstruction estimate \eqref{eq:reconstruction-vector-estimate}, we have
\begin{align}
    \bigl\lvert \big\langle \average{\Ru(-\uH)},
    \jump{\vH\cdot\ntilde} \big\rangle \bigr\rvert
    \leq C_3 \delta_{\lowH} \,\| \uH \|_0\, \| \vH \|_0
    \label{eq:ah_cross_term_delta}
\end{align}
and therefore
\[
    a_{\lowH}(\uH, \vH)
    \le C \| \uH \|_{0,J} \, \| \vH \|_{0,J}
    \le C \| \uH \|_{\operatorname{div},H} \, \| \vH \|_{\operatorname{div},H},
\]
which proves the continuity of $a_{\lowH}$ on $\HdivSpace_{\lowH}^{\ag}\times\HdivSpace_{\lowH}^{\ag}$.

It remains to verify the coercivity of $a_{\lowH}$ on $\ker(\operatorname{div}_{\lowH})$. The discrete divergence term in $\|\boldsymbol v_{\lowH}\|_{\operatorname{div},H}$ vanishes on $\ker(\operatorname{div}_{\lowH})$. Hence, if
\begin{equation*}
    \delta_{\lowH}\le (4C_3)^{-1},
\end{equation*}
then \eqref{eq:ah_cross_term_delta} implies that
\[
    a_{\lowH}(\boldsymbol v_{\lowH},\boldsymbol v_{\lowH})
    \ge
    \frac12\|\boldsymbol v_{\lowH}\|_{0,J}^2
    =
    \frac12\|\boldsymbol v_{\lowH}\|_{\operatorname{div},H}^2,
    \qquad
    \boldsymbol v_{\lowH}\in \ker(\operatorname{div}_{\lowH}).
\]

  To estimate the Dirichlet boundary functional, let $G\in H^1(\Omega)$ be a lifting of $g_D$ such that $\|G\|_{1} \lesssim\|g_D\|_{H^{1/2}(\partial\Omega)}$. Aggregatewise integration by parts, projection orthogonality, and the definition of $\operatorname{div}_{\lowH}$ give
\begin{equation*}
    \begin{aligned}
      \langle g_D,\boldsymbol v_{\lowH}\cdot\ntilde
      \rangle_{\partial\Omega}
      ={}&
           (\boldsymbol v_{\lowH},\nabla G)_\Omega
           +(\operatorname{div}_{\lowH}\boldsymbol v_{\lowH},\PiQ G)_\Omega
      \\
         &+
           \sum_{\widetilde e\in\mathcal E_{\lowH}^{\ag, \circ}}
           \left\langle
           \jump{ \boldsymbol v_{\lowH} \cdot \ntilde },
           \average{R_{\lowH}\PiQ G} - G
           \right\rangle_{\widetilde e}.
\end{aligned}
\end{equation*}
Constant preservation and $L^2$ stability of $R_A$, together with the trace and Poincar\'e inequalities, yield
\begin{equation*}
    \|G-R_A\Pi_A^k G\|_{0,\widetilde e}
    \lesssim H^{1/2}|G|_{H^1(K_A^{\mathrm{out}})}.
\end{equation*}
Bounded overlap and weighted Cauchy--Schwarz therefore imply
\begin{equation*}
    \langle g_D,\boldsymbol v_{\lowH}\cdot\ntilde
    \rangle_{\partial\Omega}
    \lesssim
    \|g_D\|_{H^{1/2}(\partial\Omega)}
    \|\boldsymbol v_{\lowH}\|_{\operatorname{div},H}.
\end{equation*}
  
Combining these estimates with the continuity of $a_{\lowH}$ and $b_{\lowH}$, the coercivity of $a_{\lowH}$ on $\ker(\operatorname{div}_{\lowH})$ and the established pressure inf--sup condition, the Brezzi theorem implies that the discrete solution $(\boldsymbol u_{\lowH},p_{\lowH})$ exists uniquely and satisfies
\[
    \|\boldsymbol u_{\lowH}\|_{\operatorname{div},H}
    +
    \|p_{\lowH}\|_0
    \le
    C\bigl(
    \|f\|_{L^2(\Omega)}
    +
    \|g_D\|_{H^{1/2}(\partial\Omega)}
    \bigr),
\]
where $C$ is independent of $h$ and $H$.

\end{proof}

\subsection{A commuting projection}
\label{subsec:commuting-projection}

Since $\IH$ generally lacks the commuting property of the canonical Raviart--Thomas interpolator, we construct a commuting projection by introducing a correction to $\IH$.  Define the local and global zero average space
\[
  \mathbb P_k^0(A)
  :=\{q\in\mathbb P_k(A):(q,1)_A=0\},
\]
\[
  Q_{\lowH}^0
  :=\{q_{\lowH}\in Q_{\lowH}^{\ag}:q_{\lowH}|_A\in\mathbb P_k^0(A), 
                     \ \forall A\in\mathcal A_{\lowH}^{\ag}\},
\]
and the zero edge moment space
\begin{equation}
  W_{\!\lowH}^0
  :=\left\{
    \boldsymbol w_{\lowH}\in V_{\lowH}^{\ag}:
    \begin{array}{l}
      \mathsf D_{\widetilde e,j}^{\mathrm{RT}}
        (\boldsymbol w_{\lowH}|_A)=0\\[1mm]
      \forall A\in\mathcal A_{\lowH}^{\ag},\quad
      \widetilde e\in\mathcal E(A),\quad j=1,\ldots,k+1
    \end{array}
  \right\}. \notag
\end{equation}

Let $\chi_A\in Q_{\lowH}^{\ag}$ denote the characteristic function of $A$. By the preservation of the total normal flux across each virtual edge, the identity $R_A1=1$, and the definition of $b_{\lowH}$, we obtain, for every $A\in\mathcal A_{\lowH}^{\ag}$,
\begin{equation}
  \label{eq:commuting-constant-compatibility}
  b_{\lowH}
  (\boldsymbol\tau-\IH\boldsymbol\tau,\chi_A)=0,
  \qquad
  \forall\boldsymbol\tau\in H^1(\Omega)^2.
\end{equation}
Thus, although $\IH$ does not in general commute with $b_{\lowH}$, it satisfies a commuting identity with respect to all aggregatewise constant test functions. The remaining commuting defect therefore has zero mean on each aggregate, and the commuting projection construction reduces to lifting this mean zero defect.

By the definition of $W_{\lowH}^0$, we have
\begin{equation}
  b_{\lowH}(\boldsymbol w_{\lowH},\chi_A)=0,
  \qquad
  \forall\boldsymbol w_{\lowH}\in W_{\lowH}^0, \notag
\end{equation}
which implies

\begin{equation*}
  \operatorname{div}_{\lowH}W_{\lowH}^0
  \subset Q_{\lowH}^0.
\end{equation*}

\begin{lemmaa}\label{lem:commuting-scaled-lifting} Suppose that the admissibility assumptions (G1)--(G4) hold and the unisolvence condition \eqref{eq:assumption_unisolve} is satisfied.
There exists a constant $\delta_{\rm com}>0$, such that, whenever
\begin{equation}
    \label{eq:assumption_lift}
    \delta_{\lowH}\le\delta_{\rm com},
\end{equation}
there is a linear operator
\[
    \Lift:Q_{\lowH}^0\longrightarrow W_{\lowH}^0
\]
satisfying
\[
    \operatorname{div}_{\lowH} \Lift g_{\lowH}=g_{\lowH},
    \qquad
    \|\Lift g_{\lowH}\|_{0}
    \le CH\|g_{\lowH}\|_{0},
    \qquad
    \forall g_{\lowH}\in Q_{\lowH}^0.
\]
The threshold $\delta_{\rm com}$ and the constant $C$ depend only on $k$ and the fixed admissibility parameters, and are independent of $h$ and $H$.
\end{lemmaa}

\begin{proof}
  When $k=0$, $Q_{\lowH}^0=\{0\}$ and we set $\Lift =0$. From now on, we assume $k\ge1$.

\emph{Straight edge triangle lifting.} For the coarse triangle $K$ associated with $A=A_K$, set
\[
    B_k(K)
    :=\{\boldsymbol w\in\mathrm{RT}_k(K):
             \boldsymbol w\cdot\boldsymbol n=0
             \text{ on }\partial K\}.
\]
Then
\[
    \nabla\cdot B_k(K)=\mathbb P_k^0(K).
\]
To see this, first, the inclusion follows from the divergence theorem. Then, if $r\in\mathbb P_k^0(K)$ is orthogonal to $\nabla\cdot B_k(K)$, integration by parts gives
\[
    (\boldsymbol w,\nabla r)_K=0,
    \qquad\forall\boldsymbol w\in B_k(K).
\]
The interior RT moments against $[\mathbb P_{k-1}(K)]^2$ can be prescribed arbitrarily, and all edge moments are zero. Since $\nabla r\in[\mathbb P_{k-1}(K)]^2$, we conclude that $\nabla r=0$ and consequently $r=0$.

  Let $\mathcal B_Kr$ be the minimum $L^2(K)$ norm element of $B_k(K)$ with divergence $r$. Thus we obtain a linear right inverse $\mathcal B_K:\mathbb P_k^0(K)\to B_k(K)$. The finite dimensional stability on the reference triangle, the contravariant Piola scaling, and the minimizing property give
\begin{equation}
    \label{eq:commuting-reference-lifting}
    \nabla\cdot\mathcal B_Kr=r,
    \qquad
    \|\mathcal B_Kr\|_{0,K}\le CH\|r\|_{0,K}.
\end{equation}

  \emph{Transfer to aggregate moment bubbles.} Let $\boldsymbol w\in \mathrm{RT}_k(K)$. Let \(\mathcal D_0^{\mathrm{RT}}\) and \(\mathcal D_A^{\mathrm{RT}}\) be the normalized standard and aggregate RT degree of freedom vectors, respectively. The degrees of freedom are given by \eqref{eq:edge-dof0}--\eqref{eq:cell-dof0} and \eqref{eq:edge-dof}--\eqref{eq:cell-dof}.

By Theorem \ref{thm:agg-rtk-stable-unisolvence}, we know that if \(\delta_{\lowH}\le\delta_{\rm dof}\), then both systems of degree of freedom are uniformly unisolvent. Hence there is a unique linear operator
\[
    \mathcal E_A:\mathrm{RT}_k(K)\longrightarrow\mathrm{RT}_k(A)
\]
defined by
\begin{equation}
    \mathcal D_A^{\mathrm{RT}}(\mathcal E_A\boldsymbol w)
    =
    \mathcal D_0^{\mathrm{RT}}(\boldsymbol w).
    \label{eq:aggregate-rt-transfer-definition}
\end{equation}
The stable unisolvence estimate and the previously established degree of freedom perturbation bound give
\[
    \|\boldsymbol z\|_{0,A}
    \le
    C H\,
    \|\mathcal D_A^{\mathrm{RT}}(\boldsymbol z)\|_{\ell^2}
    \qquad
    \forall \boldsymbol z\in\mathrm{RT}_k(A),
\]
and
\[
    \bigl\|
    \mathcal D_A^{\mathrm{RT}}(\boldsymbol w)
    -
    \mathcal D_0^{\mathrm{RT}}(\boldsymbol w)
    \bigr\|_{\ell^2}
    \le
    C\delta_{\lowH} H^{-1}\|\boldsymbol w\|_{0,K}.
\]
Therefore, using \eqref{eq:aggregate-rt-transfer-definition},
\[
    \begin{aligned}
      \|\mathcal E_A\boldsymbol w-\boldsymbol w\|_{0,A}
      &\le
        C H\,
        \bigl\|
        \mathcal D_A^{\mathrm{RT}}
        (\mathcal E_A\boldsymbol w-\boldsymbol w)
        \bigr\|_{\ell^2}
      \\
      &=
        C H\,
        \bigl\|
        \mathcal D_0^{\mathrm{RT}}(\boldsymbol w)
        -
        \mathcal D_A^{\mathrm{RT}}(\boldsymbol w)
        \bigr\|_{\ell^2}
      \\
      &\le
        C\delta_{\lowH}\|\boldsymbol w\|_{0,K}.
\end{aligned}
\]
Since \(\mathcal E_A\boldsymbol w-\boldsymbol w\in\mathrm{RT}_k(A)\), the polynomial inverse estimate on the aggregate yields
\begin{equation}
    \label{eq:commuting-transfer-perturbation}
    \|\mathcal E_A\boldsymbol w-\boldsymbol w\|_{0,A}
    +
    H\bigl\|
    \nabla\!\cdot
    (\mathcal E_A\boldsymbol w-\boldsymbol w)
    \bigr\|_{0,A}
    \le
    C\delta_{\lowH}\|\boldsymbol w\|_{0,K}.
\end{equation}
Moreover, $\mathcal E_A$ maps $B_k(K)$ to fields whose virtual edge flux moments vanish.

Given $g_A\in\mathbb P_k^0(A)$, define the mean correction
\[
    \mathcal S_Kg_A
    :=g_A-\frac1{|K|}\int_Kg_A\,\mathrm dx.
\]
Then $\mathcal S_Kg_A\in\mathbb P_k^0(K)$ and, by the equivalence of polynomial norms, $\|\mathcal S_Kg_A\|_{0,K}\le C\|g_A\|_{0,A}$. Define the aggregatewise lifting
\begin{equation}
    (\LiftAppr  g_{\lowH})|_A
    :=\mathcal E_A\mathcal B_K\mathcal S_K(g_{\lowH}|_A). \notag
\end{equation}
By construction, $\LiftAppr g_{\lowH}\in W_{\lowH}^0$. The stability of $\mathcal E_A$ and $\mathcal S_K$, together with \eqref{eq:commuting-reference-lifting}, yields
\begin{equation}
    \label{eq:commuting-approximate-lifting-bound}
    \|\LiftAppr g_{\lowH}\|_{0}\le CH\|g_{\lowH}\|_{0}.
\end{equation}

\emph{Perturbation of the reconstructed divergence.} We show that
\begin{equation}
    \label{eq:commuting-divergence-perturbation}
    |b_{\lowH}(\LiftAppr g_{\lowH},v_{\lowH})-(g_{\lowH},v_{\lowH})_\Omega|
    \le C_{\rm pert}\delta_{\lowH}\|g_{\lowH}\|_{0}\|v_{\lowH}\|_{0}
    \qquad\forall g_{\lowH},v_{\lowH}\in Q_{\lowH}^0.
\end{equation}
On $A=A_K$, write
\[
    \boldsymbol w_K:=\mathcal B_K\mathcal S_Kg_A,
    \qquad
    \boldsymbol w_A:=\mathcal E_A\boldsymbol w_K.
\]
For any $v_A \in \mathbb P_k^{0}(A)$, since $v_A$ has zero mean on $A$,
\[
    (\nabla\cdot\boldsymbol w_K,v_A)_A
    = (\mathcal S_Kg_A, v_A)_A
    = (g_A,v_A)_A,
\]
so \eqref{eq:commuting-transfer-perturbation} and \eqref{eq:commuting-reference-lifting} imply for any $\boldsymbol w_A \in \mathrm{RT}_k$ and $v_A \in \mathbb P_k^0(A)$
\begin{equation}
    \label{eq:commuting-volume-perturbation}
    \begin{aligned}
      |(\nabla\cdot\boldsymbol w_A, v_A)_A
                      -(g_A,v_A)_A|
      & =
      |(\nabla\cdot(\mathcal E_A \boldsymbol w_K-\boldsymbol w_K),v_A)_A| \\
      & \lesssim
        \delta_{\lowH} H^{-1} \|\boldsymbol w_K\|_{0,A} \|v_A\|_{0,A} \\
      & \lesssim
        \delta_{\lowH}\|g_A\|_{0,A}\|v_A\|_{0,A}.
\end{aligned}
\end{equation}
By Lemma \ref{lem:ag-rt-flux-jump-pairing} and \eqref{eq:commuting-approximate-lifting-bound},
\begin{equation}
    \label{eq:commuting-interface-perturbation}
    \begin{aligned}
      \left|
        \big\langle
          [\![\LiftAppr g_{\lowH}\cdot\ntilde]\!],
          \{\!\{R_{\lowH}v_{\lowH}\}\!\}
        \big\rangle_{\mathcal E_{\lowH}^{\ag, \circ}}
      \right|
      &\lesssim
        \delta_{\lowH} H^{-1}
        \|\LiftAppr g_{\lowH}\|_{0}\|v_{\lowH}\|_{0} \\
      &\lesssim \delta_{\lowH}\|g_{\lowH}\|_{0}\|v_{\lowH}\|_{0}.
\end{aligned}
\end{equation}
Summing \eqref{eq:commuting-volume-perturbation} and using \eqref{eq:commuting-interface-perturbation} proves \eqref{eq:commuting-divergence-perturbation}.

  \emph{Exact lifting.} Since $\operatorname{div}_{\lowH}W_{\lowH}^0 \subset Q_{\lowH}^0$, we may define
\[
    T_{\lowH}:=\operatorname{div}_{\lowH} \LiftAppr :Q_{\lowH}^0\to Q_{\lowH}^0.
\]
Then \eqref{eq:commuting-divergence-perturbation} implies that
\[
    \|T_{\lowH}-\mathrm{Id}\|_{\mathcal L(Q_{\lowH}^0,Q_{\lowH}^0)}
    \le C_{\mathrm{com}}\delta_{\lowH},
\]
where the operator norm is induced by $L^2(\Omega)$. Let us choose $\delta_{\rm com}$ so that $C_{\mathrm{com}}\delta_{\rm com}\le1/2$. Then, for any $\delta_{\lowH} \leq \delta_{\rm com}$, the operator $T_{\lowH}$ is invertible and $\|T_{\lowH}^{-1}\|\le2$. Define
\begin{equation}
    \Lift :=\LiftAppr T_{\lowH}^{-1}. \notag
\end{equation}
Then $\operatorname{div}_{\lowH} \Lift =\mathrm{Id}$ on $Q_{\lowH}^0$, and \eqref{eq:commuting-approximate-lifting-bound} yields the asserted $H$ scaled bound.
\end{proof}

For $\boldsymbol\tau \in H^1(\Omega) + \HdivSpace_{\lowH}^{\ag}$, define
\begin{align}
  g_{\boldsymbol\tau}
  := &\operatorname{div}_{\lowH}
       (\boldsymbol\tau-\IH\boldsymbol\tau), \notag \\
  \PiRT\boldsymbol\tau
   := &\IH\boldsymbol\tau+\Lift g_{\boldsymbol\tau}.
  \label{eq:commuting-projection-definition}
\end{align}
By \eqref{eq:commuting-constant-compatibility} we have $g_{\boldsymbol\tau}\in Q_{\lowH}^0$, so $\PiRT$ is well defined. Lemma~\ref{lem:commuting-scaled-lifting} gives the commuting identity and its equivalent weak form:
\begin{align}
  \operatorname{div}_{\lowH} \PiRT\boldsymbol\tau
  &=\operatorname{div}_{\lowH}\boldsymbol\tau, \notag\\
  b_{\lowH}(\boldsymbol\tau-\PiRT\boldsymbol\tau,q_{\lowH})
  &=0, \qquad\forall q_{\lowH}\in \DGSpace_{\lowH}^{\ag}.
    \label{eq:commuting-identy}
\end{align}
Since $\Lift g_{\boldsymbol\tau}\in W_{\lowH}^0$, the virtual edge flux moments are preserved:
\begin{equation}
  \mathsf D_{\widetilde e,j}^{\mathrm{RT}}
       ((\PiRT\boldsymbol\tau)|_A)
  =
  \mathsf D_{\widetilde e,j}^{\mathrm{RT}}
       (\boldsymbol\tau|_A),
  \qquad
  \widetilde e\in\mathcal E(A),\quad j=1,\ldots,k+1. \notag
\end{equation}
Moreover, $\IH\boldsymbol v_{\lowH}=\boldsymbol v_{\lowH}$ implies $g_{\boldsymbol v_{\lowH}}=0$ and hence $\PiRT\boldsymbol v_{\lowH}=\boldsymbol v_{\lowH}$ for every $\boldsymbol v_{\lowH}\in \HdivSpace_{\lowH}^{\ag}$. When $k=0$, this construction gives $\PiRT=\IH$. Note that although $\LiftAppr $ is aggregatewise, $\Lift $ and $\PiRT$ are generally not local because $T_{\lowH}^{-1}$ leads to the coupling across the interface.

\begin{lemmaa}\label{lem:commuting-approximation} Under the assumptions of Lemma~\ref{lem:commuting-scaled-lifting}, suppose $1\le s\le k+1$ and $\boldsymbol\tau\in [H^s(\Omega)]^2$. 
Then
\begin{equation}
    \label{eq:commuting-approximation}
    \|\boldsymbol\tau-\PiRT\boldsymbol\tau\|_{0}
    +H|\boldsymbol\tau-\PiRT\boldsymbol\tau|_{1}
    \le CH^s|\boldsymbol\tau|_{H^s(\Omega)}.
\end{equation}
  In particular, for $s=k+1$,
\[
    \|\boldsymbol\tau-\PiRT\boldsymbol\tau\|_{0}
    \le CH^{k+1}
    |\boldsymbol\tau|_{H^{k+1}(\Omega)}.
\]
The constant $C$ is independent of $h$ and $H$.
\end{lemmaa}

\begin{proof}
Let us define
\[
  \boldsymbol e_{\lowH}
  :=\boldsymbol\tau-\IH\boldsymbol\tau .
\]
By Lemma \ref{lem:agg-rt-interpolation-approximation},
\begin{align}
  \|\boldsymbol e_{\lowH}\|_{0}
  +H|\boldsymbol e_{\lowH}|_{1}
  &\le
  C H^s|\boldsymbol\tau|_{H^s(\Omega)},
  \label{eq:proof-interpolation-error}
  \\
  H^{1/2}
  \bigl\|
    \jump{\boldsymbol e_{\lowH}\cdot\ntilde}
  \bigr\|_{0,\mathcal E_{\lowH}^{\ag,\circ}}
  &\le
  C H^s|\boldsymbol\tau|_{H^s(\Omega)} .
  \label{eq:proof-interpolation-jump}
\end{align}

Next, we estimate the divergence residual
\[
  g_{\boldsymbol\tau}
  :=
  \operatorname{div}_{\lowH}\boldsymbol e_{\lowH} .
\]
For any \(q_{\lowH}\in\DGSpace_{\lowH}^{\ag}\), the definition of \(\operatorname{div}_{\lowH}\) gives
\begin{align*}
  (g_{\boldsymbol\tau},q_{\lowH})_\Omega
  &=
  (\nabla_{\lowH}\!\cdot\boldsymbol e_{\lowH},q_{\lowH})_\Omega
  -
  \sum_{\widetilde e\in\mathcal E_{\lowH}^{\ag,\circ}}
  \left\langle
    \jump{\boldsymbol e_{\lowH}\cdot\ntilde},
    \average{R_{\lowH}q_{\lowH}}
  \right\rangle_{\widetilde e}.
\end{align*}
Therefore, with \eqref{eq:qH_on_Eh}, we obtain
\begin{align*}
  |(g_{\boldsymbol\tau},q_{\lowH})_\Omega|
  &\le
  C\left(
    |\boldsymbol e_{\lowH}|_{1}
    +
    H^{-1/2}
    \bigl\|
      \jump{\boldsymbol e_{\lowH}\cdot\ntilde}
    \bigr\|_{0,\mathcal E_{\lowH}^{\ag,\circ}}
  \right)
  \|q_{\lowH}\|_{0},
\end{align*}
then with \eqref{eq:proof-interpolation-error} and \eqref{eq:proof-interpolation-jump}, we obtain
\begin{align}
  \|g_{\boldsymbol\tau}\|_{0}
  &\le
  C\left(
    |\boldsymbol e_{\lowH}|_{1}
    +
    H^{-1/2}
    \bigl\|
      \jump{\boldsymbol e_{\lowH}\cdot\ntilde}
    \bigr\|_{0,\mathcal E_{\lowH}^{\ag,\circ}}
  \right)
  \notag
  \\
  &\le
  C H^{s-1}
  |\boldsymbol\tau|_{H^s(\Omega)} .
\notag
\end{align}

Define the lifting correction
\[
  \boldsymbol z_{\lowH}
  :=
  \Lift g_{\boldsymbol\tau}.
\]
The scaled lifting estimate gives
\[
  \|\boldsymbol z_{\lowH}\|_{0}
  \le
  C H\|g_{\boldsymbol\tau}\|_{0}
  \le
  C H^s|\boldsymbol\tau|_{H^s(\Omega)} .
\]
The polynomial inverse estimate further implies
\begin{equation}
  \|\boldsymbol z_{\lowH}\|_{0}
  +
  H|\boldsymbol z_{\lowH}|_{1}
  \le
  C H^s|\boldsymbol\tau|_{H^s(\Omega)} .
  \label{eq:proof-lifting-error}
\end{equation}

Finally, by the definition of \(\PiRT\) in \eqref{eq:commuting-projection-definition},
\[
  \boldsymbol\tau-\PiRT\boldsymbol\tau
  =
  \boldsymbol\tau-\IH\boldsymbol\tau-\Lift g_{\boldsymbol\tau}
  =
  \boldsymbol e_{\lowH}-\boldsymbol z_{\lowH} .
\]
Therefore, using the triangle inequality and \eqref{eq:proof-interpolation-error} and \eqref{eq:proof-lifting-error}, we obtain
\[
  \|\boldsymbol\tau-\PiRT\boldsymbol\tau\|_{0}
  +
  H|\boldsymbol\tau-\PiRT\boldsymbol\tau|_{1}
  \le
  C H^s|\boldsymbol\tau|_{H^s(\Omega)} .
\]
The constant \(C\) is independent of \(h\) and \(H\). This concludes the proof of the stated estimate.
\end{proof}

\subsection{Convergence}
\label{subsec:error}

We first estimate the flux error, followed by the pressure error, the pressure supercloseness error, and finally the reconstruction error for the pressure.

Throughout this subsection, $(\boldsymbol u,p)$ denotes the exact solution and $(\uH,\pH)$ denotes the solution of~\eqref{eq:coarse-problem}.  Let us decompose the flux and pressure errors
\begin{equation}
  \boldsymbol e_{u} := \mathbf u_{\lowH}-\mathbf u, \qquad e_p := p_{\lowH}-p, 
    \label{eq:error_up}
\end{equation}
into discrete and projection errors:
\begin{equation}
  \label{eq:error_split}
  \begin{aligned}
    \mathbf u_{\lowH}-\mathbf u
    &=
    \underbrace{(\mathbf u_{\lowH}-\PiRT \mathbf u)}_{\boldsymbol\xi_u}
    +
    \underbrace{(\PiRT \mathbf u-\mathbf u)}_{\boldsymbol\eta_u},
    \\
    p_{\lowH}-p
    &=
    \underbrace{(p_{\lowH}-\PiQ p)}_{\xi_p}
    +
    \underbrace{(\PiQ p-p)}_{\eta_p}.
\end{aligned}
\end{equation}

\begin{lemmaa}\label{lem:flux-error} Suppose that the admissibility conditions (G1)--(G4) hold and $\delta_{\lowH}$ satisfies \eqref{eq:assumption_unisolve}, \eqref{eq:assumption_infsup}, and \eqref{eq:assumption_lift}.
If $p\in H^{k+2}(\Omega)$, then there exists a constant $\delta_{\rm err}>0$, depending only on $k$ and the uniform geometric constants, such that, whenever
\begin{equation}
    \label{eq:assumption_err}
    \delta_{\lowH}\le\delta_{\rm err},
\end{equation}
the solution $(\uH,\pH)$ of \eqref{eq:coarse-problem} satisfies
\begin{align}
    \|\uH-\PiRT\boldsymbol u\|_{0,J}
    &\le C H^{k+1}|p|_{k+2},
      \label{eq:error_xiu}\\
    \|\uH-\boldsymbol u\|_{\operatorname{div},H}
    &\le C H^{k+1}|p|_{k+2},
      \label{eq:error_u}
\end{align}
where $C>0$ is a constant independent of $h$ and $H$.
\end{lemmaa}

\begin{proof}
  For any $q_{\lowH}\in\DGSpace^{\ag}_{\lowH}$, the commuting property of $\PiRT$ and the discrete conservation equation imply, respectively,
\begin{align}
    b_{\lowH}(\etau, q_{\lowH}) &= 0, \notag \\
    b_{\lowH}(\Eu, q_{\lowH}) &= 0.
                          \label{eq:div_eu}
\end{align}
Since $\Eu=\xiu+\etau$, subtracting these two identities yields
\begin{equation}
    \label{eq:div_xiu}
    \begin{aligned}
      0 = b_{\lowH}(\xiu, q_{\lowH})
      &= (\nabla_{\lowH}\cdot\xiu, q_{\lowH})
        -
        \big\langle
        \jump{\xiu\cdot\ntilde},
        \average{\Rp q_{\lowH}}
        \big\rangle.
\end{aligned}
\end{equation}

On the other hand, testing \eqref{eq:u_plus_grad_p} with $\vH$ and integrating by parts elementwise gives
\begin{equation}
    (\mathbf u, \vH)
    - (p, \nabla_{\lowH}\cdot\vH)
    + \big\langle
    p, \jump{\vH\cdot\ntilde}
    \big\rangle = \langle  -g_D, \vH\cdot\ntilde  \rangle_{\partial \Omega}. \notag
\end{equation}
Subtracting this equation from \eqref{eq:uHvH_detail} and using \eqref{eq:error_up}, we obtain
\begin{align}
    \label{eq:eu_vh}
    (\Eu, \vH)
    + H \big\langle \jump{\Eu\cdot\ntilde},
      \jump{\vH\cdot\ntilde}       \big\rangle
    + \big\langle \jump{\Eu \cdot\ntilde},
      \average{\Ru(-\vH)} \big\rangle & \nonumber\\
    - (\Ep, \nabla_{\lowH} \cdot \vH)
    + \big\langle \average{\RH(\pH, -\uH) - p},
      \jump{\vH\cdot\ntilde}  \big\rangle & = 0. 
\end{align}
Since $\nabla_{\lowH} \cdot \vH \in \DGSpace^{\ag}_{\lowH} $, we have
\begin{equation}
    (\Ep, \nabla_{\lowH} \cdot \vH)
    = (\pH - p, \nabla_{\lowH} \cdot \vH)
    = (\pH - \PiQ p, \nabla_{\lowH} \cdot \vH)
    = (\xip, \nabla_{\lowH} \cdot \vH).
    \label{eq:ep_divvH}
\end{equation}
Define the pressure reconstruction error associated with the projections of \(p\) and \(\nabla p\) by
\begin{equation}
    \label{eq:101}
    e_p^{k+1} := \RH(\PiQ p, \PiRT(\nabla p)) - p,   
\end{equation}
then, by Lemma \ref{lem:enhanced-reconstruction-global} and Lemma \ref{lem:commuting-approximation},
\begin{equation}
    \label{eq:error_p_k1}
    \| e_p^{k+1} \|_0 \leq C H^{k+2} |p|_{k+2}.
\end{equation}
By the error split \eqref{eq:error_split} and $\mathbf u=-\nabla p$ from \eqref{eq:u_plus_grad_p} with $\kappa=1$, we have $\pH=\PiQ p+\xip$ and $-\uH=\PiRT(\nabla p)-\xiu$. Since the reconstruction is linear in its arguments, it follows that
\begin{equation}
    \label{eq:ph_ep}
    \RH(\pH, -\uH) - p =  \RH(\xip, -\xiu) +  e_p^{k+1}.
\end{equation}
Substituting \eqref{eq:ep_divvH} and \eqref{eq:ph_ep} into \eqref{eq:eu_vh}, we obtain
\begin{align}
    (\Eu, \vH)
    + H \big\langle \jump{\Eu\cdot\ntilde},
      \jump{\vH\cdot\ntilde}       \big\rangle
    + \big\langle \jump{\Eu \cdot\ntilde},
      \average{\Ru(-\vH)} \big\rangle & \nonumber\\
    - (\xip, \nabla_{\lowH} \cdot \vH)
    + \big\langle \average{ \RH(\xip, -\xiu) +  e_p^{k+1}  },
      \jump{\vH\cdot\ntilde}  \big\rangle & = 0 
    \label{eq:eu_vh2}
\end{align}
and with the error split \eqref{eq:error_split}, we have
\begin{align}
    \label{eq:xiu_vh}
    &(\xiu, \vH)
    + H \big\langle \jump{\xiu\cdot\ntilde},
      \jump{\vH\cdot\ntilde}       \big\rangle
    + \big\langle \jump{\xiu \cdot\ntilde},
      \average{\Ru(-\vH)} \big\rangle \nonumber \\
    &- (\xip, \nabla_{\lowH} \cdot \vH)
    + \big\langle \average{\RH(\xip, -\xiu)},
    \jump{\vH\cdot\ntilde}  \big\rangle \nonumber \notag \\
  =\,&  - (\etau, \vH)
    - H \big\langle \jump{\etau\cdot\ntilde},
       \jump{\vH\cdot\ntilde}       \big\rangle
    - \big\langle \jump{\etau \cdot\ntilde},
       \average{\Ru(-\vH)} \big\rangle \nonumber \notag \\
    &
    - \big\langle \average{e_p^{k+1}},
    \jump{\vH\cdot\ntilde}  \big\rangle. 
\end{align}

Setting $q_{\lowH}=\xip$ in \eqref{eq:div_xiu} yields
\begin{equation}
    \label{eq:div_xiu_xip}
    (\nabla_{\lowH}\cdot\xiu,\xip)
    -
    \big\langle
    \jump{\xiu\cdot\ntilde},
    \average{\Rp\xip}
    \big\rangle = 0.
\end{equation}
Testing \eqref{eq:xiu_vh} with $\vH=\xiu$ and using \eqref{eq:div_xiu_xip} to cancel the terms involving $\xip$, we get
\begin{align}
    &(\xiu, \xiu)
    + H \big\langle \jump{\xiu\cdot\ntilde},
      \jump{\xiu\cdot\ntilde}       \big\rangle
    + 2 \big\langle \jump{\xiu \cdot\ntilde},
      \average{\Ru(-\xiu)} \big\rangle \nonumber \\
  =\,&   -  (\etau, \xiu)
    - H \big\langle \jump{\etau\cdot\ntilde},
       \jump{\xiu\cdot\ntilde}       \big\rangle
    - \big\langle \jump{\etau \cdot\ntilde},
       \average{\Ru(-\xiu)} \big\rangle \nonumber \notag \\
    &
    - \big\langle \average{e_p^{k+1}},
    \jump{\xiu\cdot\ntilde}  \big\rangle. 
    \label{eq:xiu_xiu}
\end{align}

By Lemma \ref{lem:ag-rt-flux-jump-pairing} and the stability of the reconstruction operator $\Ru$, we obtain
\begin{align*}
    \left|
    \big\langle
    \jump{\xiu \cdot \ntilde}, \average{\Ru(-\xiu)}
    \big\rangle
    \right|
    &\le C \frac{\delta_{\lowH}}{H}
      \|\xiu\|_{0}
      \|\Ru(-\xiu)\|_{0} \\
    &\le C\delta_{\lowH} \|\xiu\|_{0}^2.
\end{align*}
Thus, for sufficiently small $\delta_{\lowH}$, this contribution can be absorbed into the term $\|\xiu\|_{0}^2$, and the left hand side of \eqref{eq:xiu_xiu} is bounded from below by $c\|\xiu\|_{0}^2$ for some constant $c>0$.

Applying Lemma \ref{cor:agg-rt-normal-trace} to the terms of RHS of equation \eqref{eq:xiu_xiu}, we have
\begin{align*}
    \|\xiu\|_{0, J}^2 \lesssim &
                           \|\etau\|_{0}\|\xiu\|_{0}
                           + H^{1/2} \| \jump{\etau\cdot\ntilde} \|_{0, \mathcal E_{\lowH}^{\ag, \circ} } 
                           \|\xiu \|_{0} \\
                         & + H^{-1/2} \|e_p^{k+1}\|_{0, \mathcal E_{\lowH}^{\ag, \circ}} \|\xiu\|_{0}
\end{align*}
Combining Lemma \ref{lem:commuting-approximation} and \eqref{eq:error_p_k1} proves \eqref{eq:error_xiu}. Furthermore, by the triangle inequality, we have
\begin{equation}
    \|\uH-\boldsymbol u\|_{0,J}
    \le C H^{k+1}|p|_{k+2}.
    \notag
\end{equation}
Since $\divH \uH = \divH \boldsymbol u$, we also obtain \eqref{eq:error_u}.
\end{proof}

\begin{lemmaa}\label{lem:error_p} Assume that the admissibility assumptions (G1)--(G4) hold and $\delta_{\lowH}$ satisfies the conditions \eqref{eq:assumption_unisolve}, \eqref{eq:assumption_infsup}, \eqref{eq:assumption_lift} and \eqref{eq:assumption_err}.
If $p\in H^{k+2}(\Omega)$, then the solution $(\uH, \pH)$ to the system \eqref{eq:coarse-problem} satisfies
\begin{align}
    \|\pH - p\|_{0} \leq& C H^{k+1}
                               |p|_{k+2}.      \label{eq:error_ep}
\end{align}
\end{lemmaa}

\begin{proof}
  Now we estimate $\xi_p$.  The aggregate inf--sup condition \eqref{eq:infsup} gives
\begin{equation}
    \label{eq:infsup_xip}
    \|\xi_p\|_{0}
    \le
    C
    \sup_{0\ne\mathbf v_{\lowH}\in\HdivSpace_{\lowH}^{\ag}}
    \frac{b_{\lowH}(\mathbf v_{\lowH},\xi_p)}
    {\|\mathbf v_{\lowH}\|_{\operatorname{div},H}}.
\end{equation}
From \eqref{eq:eu_vh2}, we have
\begin{align*}
    b_{\lowH}(\mathbf v_{\lowH},\xi_p) \notag
    = &\, \notag
    (\Eu, \vH) \notag
    + H \big\langle \jump{\Eu\cdot\ntilde}, \notag
      \jump{\vH\cdot\ntilde}       \big\rangle \notag
    + \big\langle \jump{\Eu \cdot\ntilde}, \notag
      \average{\Ru(-\vH)} \big\rangle  \nonumber\\
    & \notag
    + \big\langle \average{ \Ru(-\xiu) +  e_p^{k+1}  }, \notag
      \jump{\vH\cdot\ntilde}  \big\rangle. \notag
\end{align*}
The terms of RHS of the above equation satisfy
\begin{align*}
    (\Eu, \vH) 
    + H \big\langle \jump{\Eu\cdot\ntilde},
    \jump{\vH\cdot\ntilde} \big\rangle
    & \lesssim
      \| \Eu \|_{0,J} \| \vH \|_{0,J},  \\
     \big\langle \jump{\Eu \cdot\ntilde},
    \average{\Ru(-\vH)} \big\rangle
    & \lesssim
      \left( \| \Eu \|_{0} + H | \Eu |_{1}  \right) \| \vH \|_{0}, \\
    \big\langle \average{ \Ru(-\xiu) },
    \jump{\vH\cdot\ntilde}  \big\rangle
    & \lesssim
      \| \xiu \|_{0} \| \vH \|_{0}, \\
    \big\langle \average{ e_p^{k+1}  },
    \jump{\vH\cdot\ntilde}  \big\rangle
    & \lesssim
      \frac1{H} \| e_p^{k+1} \|_{0} \| \vH \|_{0} .
\end{align*}
Therefore, with error estimate \eqref{eq:error_xiu}, \eqref{eq:error_u}, and \eqref{eq:error_p_k1}, we have
\begin{equation*}
    b_{\lowH}(\mathbf v_{\lowH},\xi_p)
    \leq  C H^{k+1} |p|_{k+2} \|\vH\|_{\operatorname{div},H},
\end{equation*}
together with \eqref{eq:infsup_xip} proves \eqref{eq:error_ep}.
\end{proof}

To show the supercloseness of $\pH$, we assume the $H^2$ regularity of the continuous homogeneous Dirichlet problem: for every $g\in L^2(\Omega)$, the solution $\phi\in H_0^1(\Omega)$ of $-\Delta\phi=g$ belongs to $H^2(\Omega)$ and satisfies
\begin{equation}
  \label{eq:dual-H2-regularity}
  \|\phi\|_{2}
  \le C\|g\|_{0}.
  \notag
\end{equation}

\begin{lemmaa}\label{lem:p_super_closeness}Under the assumptions of Lemma \ref{lem:error_p} and the dual \(H^2\) regularity, if $p\in H^{k+2}(\Omega)$, then the solution $(\uH, \pH)$ of system \eqref{eq:coarse-problem} satisfies
\begin{align}
    \|\pH - \PiQ p\|_{0} \leq
    & C H^{k+2}
      (|p|_{k+2} + |f|_{k+1}).
      \notag
\end{align}
\end{lemmaa}

\begin{proof}
  Let $\phi \in H^1_0(\Omega)\cap H^2(\Omega)$ be the solution of
\[
    -\Delta \phi = \xip,
\]
and let $\boldsymbol z := -\nabla\phi$. Then $\nabla\cdot\boldsymbol z = \xip$, and the elliptic regularity assumption implies
\[
    \|\boldsymbol z\|_1
    \le \|\phi\|_2
    \le C\|\xip\|_0.
\]
Using the commuting property \eqref{eq:commuting-identy}, we obtain
\begin{equation}
    (\divH \PiRT \boldsymbol z, q_{\lowH})
    = (\divH \boldsymbol z, q_{\lowH})
    = (\nabla \cdot \boldsymbol z, q_{\lowH})
    = (\xip, q_{\lowH}),
    \qquad
    \forall q_{\lowH} \in \DGSpace^{\ag}_{\lowH}, \notag
\end{equation}
in particular,
\begin{equation}
    \label{eq:xip_xip}
    (\divH \PiRT \boldsymbol z, \xip) = (\xip, \xip).
\end{equation}

Taking $\vH = \PiRT \boldsymbol z$ in \eqref{eq:eu_vh2} and using \eqref{eq:101}, we obtain
\begin{align*}
    (\Eu, \PiRT \boldsymbol z) \notag
    + H \big\langle \jump{\Eu\cdot\ntilde}, \notag
    \jump{\PiRT \boldsymbol z\cdot\ntilde}       \big\rangle \notag
    + \big\langle \jump{\Eu \cdot\ntilde}, \notag
    \average{\Ru(-\PiRT \boldsymbol z)} \big\rangle & \nonumber\\
    - (\xip, \nabla_{\lowH} \cdot \PiRT \boldsymbol z) \notag
    + \big\langle \average{\RH(\xip, -\xiu) + e_p^{k+1}}, \notag
      \jump{\PiRT \boldsymbol z \cdot\ntilde}  \big\rangle & = 0, \notag
\end{align*}
then using \eqref{eq:xip_xip}, we have
\begin{align}
    (\xip, \xip) &=
     \underbrace{(\Eu, \PiRT \boldsymbol z)}_{\mathrm{I}}
    + \underbrace{  \big\langle \jump{\Eu \cdot\ntilde},
                   \average{\Ru(-\PiRT \boldsymbol z)} \big\rangle
                   }_{\mathrm{II}}   \nonumber\\
                 &  + \underbrace{
                   H \big\langle \jump{\Eu\cdot\ntilde},
    \jump{\PiRT \boldsymbol z\cdot\ntilde}       \big\rangle
                    + \big\langle \average{ \Ru(-\xiu) },
      \jump{\PiRT \boldsymbol z \cdot\ntilde}  \big\rangle
      + \big\langle \average{ e_p^{k+1} },
                   \jump{\PiRT \boldsymbol z \cdot\ntilde}  \big\rangle
                   }_{\mathrm{III}}  . 
    \label{eq:error_xip_terms}
\end{align}

The term (I) can be split into two parts,
\begin{equation}
    \label{eq:120}
    (\Eu, \PiRT \boldsymbol z) = (\Eu, \PiRT \boldsymbol z - \boldsymbol z) + (\Eu, \boldsymbol z),  
\end{equation}
and the first part
\begin{equation}
    \label{eq:121}
    (\Eu, \PiRT \boldsymbol z - \boldsymbol z)
    \lesssim \| \Eu \|_{0}  H | \boldsymbol z |_{1}
    \lesssim H \| \Eu \|_{0}  \| \xip \|_{0}.  
\end{equation}

Similar to \eqref{eq:101}, we define
\begin{equation}
    e_\phi^{k+1} := \RH(\PiQ \phi, \PiRT(\nabla \phi)) - \phi, \notag
\end{equation}
and since $k \ge 0$, we have
\begin{equation}
    \label{eq:102}
    \| e_\phi^{k+1} \| \lesssim H^2\, |\phi|_2 \lesssim H^2\, \|\xip\|_0.
\end{equation}
We have
\begin{align}
    (\Eu, \boldsymbol z) =\, - (\Eu, \nabla \phi)
                         =\, (\nabla_{\lowH} \cdot \Eu, \phi) - \big\langle \jump{\Eu \cdot \ntilde}, \average{\phi}  \big\rangle, \notag
\end{align}
Since $\Rp\PiQ\phi=\RH(\PiQ\phi,\boldsymbol 0)$ and $\boldsymbol z=-\nabla\phi$, the same linearity argument applied to the definition of $e^{k+1}_\phi$ gives
\begin{equation}
    \phi - \Rp\PiQ\phi = \Ru(-\PiRT \boldsymbol z) - e^{k+1}_\phi. \notag
\end{equation}
Taking $q_{\lowH} = \PiQ \phi$ in \eqref{eq:div_eu}, we therefore have
\begin{align}
    (\Eu, \boldsymbol z) =&\, (\nabla_{\lowH} \cdot \Eu, \phi - \PiQ \phi) - \big\langle \jump{\Eu\cdot\ntilde}, \average{\phi - \Rp \PiQ \phi}  \big\rangle \notag \\
    =&\,
       (\nabla_{\lowH} \cdot \Eu, \Rp \PiQ \phi - \PiQ \phi)
       + (\nabla_{\lowH} \cdot \Eu, \phi - \Rp \PiQ \phi) - \big\langle \jump{\uH\cdot\ntilde}, \average{\phi - \Rp \PiQ \phi}  \big\rangle \notag \\
    =&\,
       (\nabla_{\lowH} \cdot \Eu, \Rp \PiQ \phi - \PiQ \phi)
       + (\nabla_{\lowH} \cdot \Eu, \Ru(-\PiRT \boldsymbol z) - e^{k+1}_\phi) \notag \\
     & - \big\langle \jump{\uH\cdot\ntilde}, \average{ \Ru(-\PiRT \boldsymbol z) - e^{k+1}_\phi}  \big\rangle \notag \\
                         =&\, 
                            \left( \nabla_{\lowH} \cdot \uH - f,\, \Rp \PiQ \phi - \PiQ \phi
                            + \Ru(-\PiRT \boldsymbol z) \right) 
                           - {  (\nabla_{\lowH} \cdot \Eu, e^{k+1}_\phi) } \notag \\
                          & - { \big\langle \jump{\uH\cdot\ntilde}, \average{ \Ru(-\PiRT \boldsymbol z)}  \big\rangle } 
                           + { \big\langle \jump{\Eu\cdot\ntilde}, \average{ e^{k+1}_\phi}  \big\rangle }.
                           \label{eq:I1234}
\end{align}

  Next, we estimate the terms in the above equation one by one. Using the reconstruction properties \eqref{eq:reconstruction-p-projection}, \eqref{eq:reconstruction-zero-xi-projection}, \eqref{eq:reconstruction-scalar-correction} and \eqref{eq:reconstruction-vector-estimate}, we obtain for the first term of RHS of \eqref{eq:I1234} that
\begin{align}
    (\nabla_{\lowH} \cdot \uH - f,\, \Rp \PiQ \phi - \PiQ \phi + \Ru(-\PiRT \boldsymbol z)) & = (- f,\,  \Rp \PiQ \phi - \PiQ \phi + \Ru(-\PiRT \boldsymbol z))  \notag \\
                                                     & = (\PiQ f - f,\, \Rp \PiQ \phi - \PiQ \phi + \Ru(-\PiRT \boldsymbol z) ) \notag \\
                                                     & \lesssim H \|\PiQ f - f\|_{0} \, \big(\|\phi\|_1 + \|\boldsymbol z\|_1\big) \notag \\
                                                                                  & \lesssim H \|\PiQ f - f\|_{0} \, \|\xip\|_0. 
                                                                                    \label{eq:I1234_1}
\end{align}
  Using \eqref{eq:102}, the second term of RHS of \eqref{eq:I1234} satisfies
\begin{align}
    (\nabla_{\lowH} \cdot \Eu,  e^{k+1}_\phi) \notag
    &\lesssim  H^2  \|\nabla_{\lowH} \cdot \Eu\|_{0} |\phi|_2 \notag \\
    &\lesssim  H^2  \|\nabla_{\lowH} \cdot \Eu\|_{0} \|\xip\|_0 \label{eq:I1234_2}
\end{align}
  The third term of RHS of \eqref{eq:I1234} cancels with the term (II) of \eqref{eq:error_xip_terms}. With trace inequality, the last term of RHS of \eqref{eq:I1234} satisfies
\begin{align}
    \big\langle \jump{\Eu\cdot\ntilde}, \average{ e^{k+1}_\phi}  \big\rangle
    & \lesssim \frac1{H} (\|\Eu\|_{0} + H |\Eu|_1 ) H^2 |\phi|_2 \notag \\
    & \lesssim H (\|\Eu\|_{0} + H |\Eu|_1 )  \|\xip\|_0 \label{eq:I1234_4}
\end{align}

  Now we verify the terms in (III) of \eqref{eq:error_xip_terms}, all of which involve $\jump{\PiRT \boldsymbol z \cdot\ntilde}$. Using \eqref{eq:commuting-approximation} we have
\begin{align*}
    \| \jump{\PiRT \boldsymbol z \cdot\ntilde} \|_{0, \mathcal E_{\lowH}^{\ag, \circ}} \notag
    &  =   \| \jump{(\PiRT \boldsymbol z - \boldsymbol z) \cdot\ntilde} \|_{0, \mathcal E_{\lowH}^{\ag, \circ}} \notag
      \notag \\
    &\lesssim \frac1{H^{1/2}} ( \|\PiRT \boldsymbol z - \boldsymbol z \|_{0} \notag
      + H |\PiRT \boldsymbol z - \boldsymbol z |_{1} ) \notag \\
    & \lesssim H^{1/2} |\boldsymbol z|_{1} \notag
    \lesssim H^{1/2} \|\xip\|_{0}  \notag
\end{align*}
  then with trace inequality, these terms satisfy
\begin{align}
    H \big\langle \jump{\Eu\cdot\ntilde},
    \jump{\PiRT \boldsymbol z\cdot\ntilde}       \big\rangle
    &\lesssim  H \big(\|\Eu\|_{0} + H\|\nabla_{\lowH} \Eu\|_{0}\big) \, \|\xip\|_{0}     \label{eq:109} \\
    \big\langle \average{ \Ru(-\xiu) },
    \jump{\PiRT \boldsymbol z \cdot\ntilde}  \big\rangle
    &\lesssim  H \|\xiu\|_{0} \, \|\xip\|_{0} \label{eq:110} \\
    \big\langle \average{ e_p^{k+1} },
    \jump{\PiRT \boldsymbol z \cdot\ntilde}  \big\rangle
    &\lesssim   \big(\|e_p^{k+1}\|_{0} + H \|\nabla_{\lowH} e_p^{k+1}\|_{0}\big) \, \|\xip\|_{0}     \label{eq:111}
\end{align}

Combining \eqref{eq:120}--\eqref{eq:121}, \eqref{eq:I1234}--\eqref{eq:I1234_4}, and \eqref{eq:109}--\eqref{eq:111}, we have
\begin{align*}
    \| \xip \|_{0} \notag
    \leq &\, C H \notag
    \Big( \|\PiQ f - f\|_{0} \notag
    +  \|\Eu\|_{0} \notag
    +  H \|\nabla_{\lowH} \cdot \Eu\|_{0} \notag
    +  \|\xiu\|_{0} \notag
    \Big) \notag \\
    &\, + \notag
    C \Big(\|e_p^{k+1}\|_{0} + H \|\nabla_{\lowH} e_p^{k+1}\|_{0} \Big), \notag
\end{align*}
and with the previous error estimates, we have
\begin{align*}
    \| \xip \|_{0} \notag
    \leq &\, C H^{k+2} \big( \lvert p \rvert_{k+2} + \lvert f \rvert_{k+1} \big). \notag
\end{align*}
\end{proof}

The pressure supercloseness estimate Lemma \ref{lem:p_super_closeness}, the flux convergence estimate Lemma \ref{lem:flux-error}, and the global reconstruction error estimate Lemma \ref{lem:enhanced-reconstruction-global} yield the following reconstruction error estimate.

\begin{theorem}
  \label{thm:reconstructed-pressure-superconvergence} Assume that the admissibility assumptions (G1)--(G4) hold, that $\delta_{\lowH}$ satisfies the conditions \eqref{eq:assumption_unisolve}, \eqref{eq:assumption_infsup}, \eqref{eq:assumption_lift} and \eqref{eq:assumption_err}, and that the dual \(H^2\) regularity holds.
If $p\in H^{k+2}(\Omega)$ and $f\in H^{k+1}(\Omega)$, then the reconstructed pressure
\[
    p_{\lowH}^\star
    :=
    \mathcal R_{\lowH}(p_{\lowH},-\uH),
\]
  satisfies
\begin{equation}
    \|p-p_{\lowH}^\star\|_{0}
    \le
    C H^{k+2}(|p|_{k+2} + |f|_{k+1}), \notag
\end{equation}
where $C$ is a constant independent of $h$ and $H$.
\end{theorem}

\section{Numerical results}
\label{sec:mixed-poisson-experiments}

We test the aggregated $\mathrm{RT}_k/\mathrm{DG}_k$ method for $k=0,1,2$ on rectangular and cloverleaf domains, solving the Poisson problem with Dirichlet boundary condition and known exact solutions.  Four grid levels are used, and both the fine and coarse grid sizes are halved at each subsequent refinement level.  Rather than applying uniform refinement, we independently generate new coarse and fine grids at each level, with the coarse vertices snapped onto the fine grids. Figures~\ref{fig:mixed-rectangle} and~\ref{fig:mixed-cloverleaf} show the resulting aggregates (solid lines) and coarse grids (dashed lines). We report $L^2$ errors of the flux, the pressure, and the reconstructed pressure $p_{\lowH}^\star$ on the fine polygonal domain, together with the successive convergence rates.

\subsection{Rectangle}
\label{subsec:mixed-rectangle}

\begin{figure}[!htbp]
  \centering
  \includegraphics[width=0.3\linewidth,keepaspectratio]{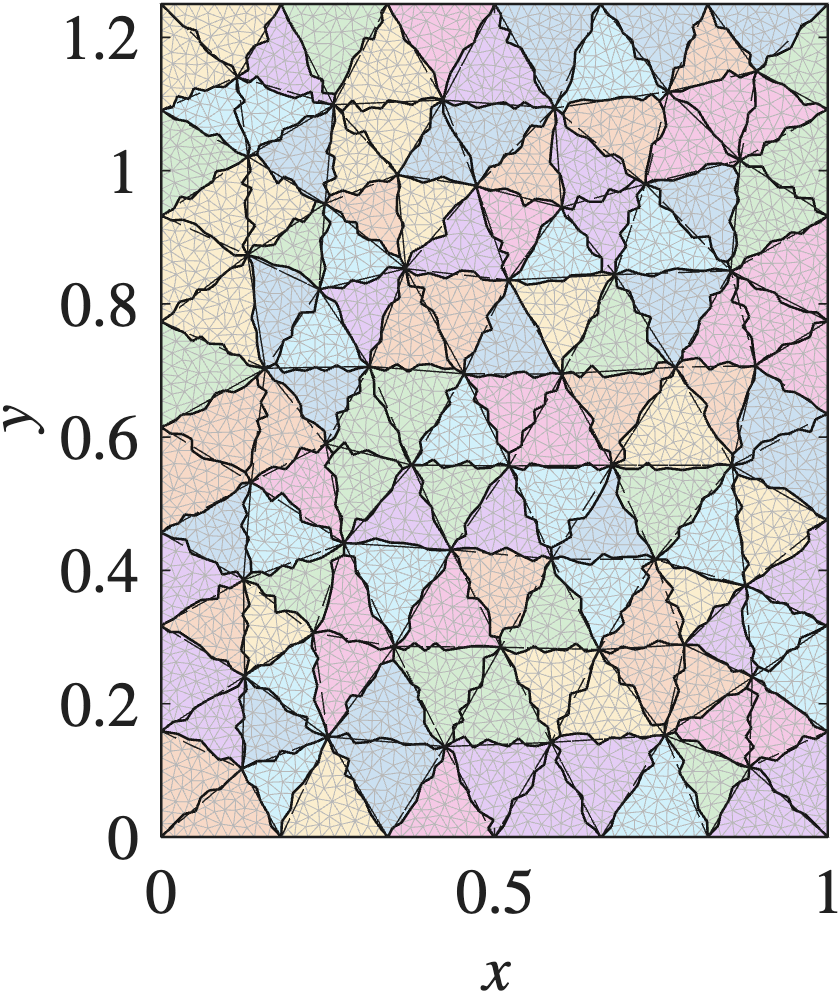}\hspace{0.06\linewidth}\includegraphics[width=0.42\linewidth,keepaspectratio]{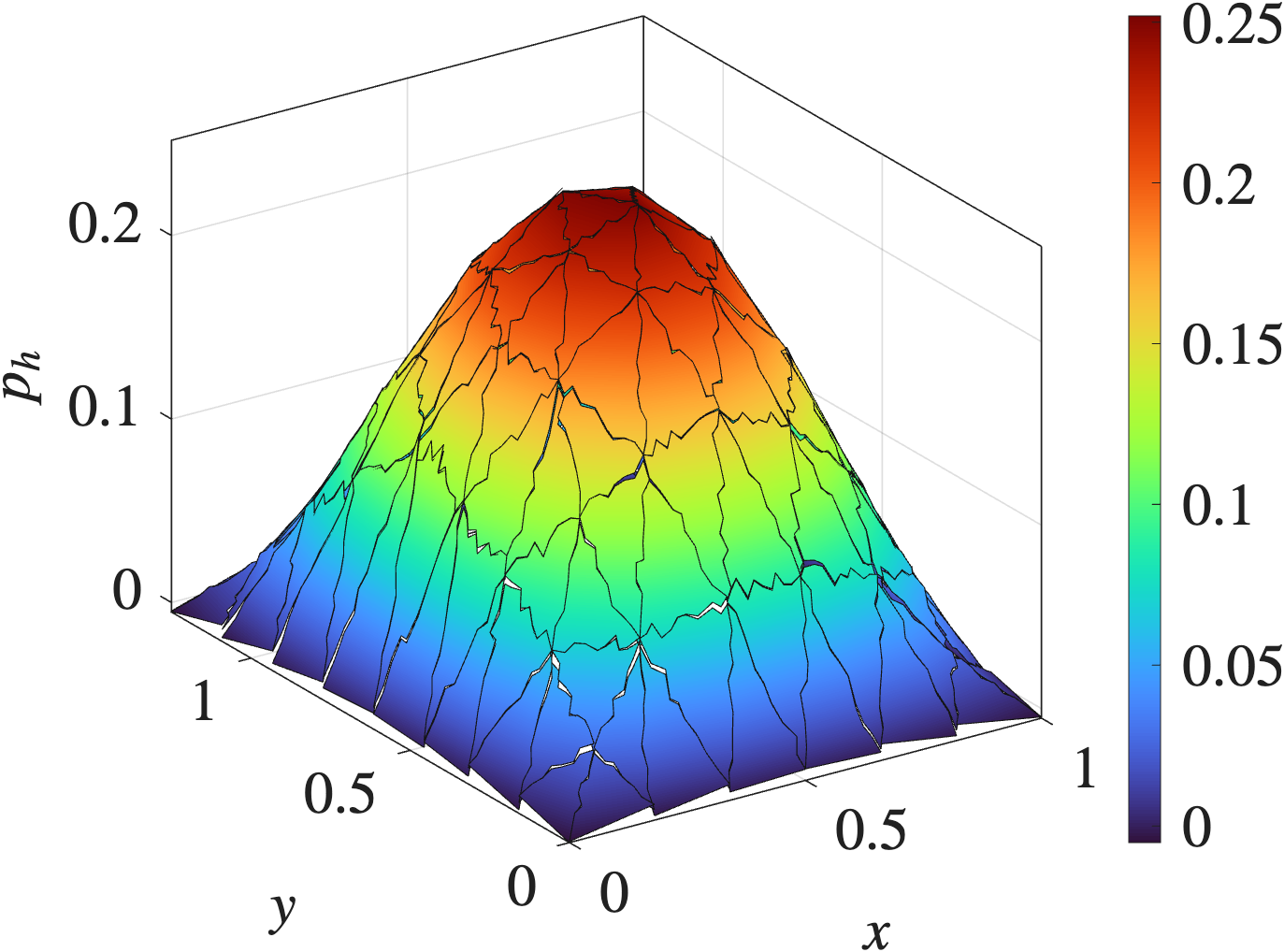}
  \caption{Rectangle, level~2. Aggregate grid (left) and computed $\mathrm{DG}_1$ pressure $p_{\lowH}$ (right).}
  \label{fig:mixed-rectangle}
\end{figure}

On \(\Omega=(0,1)\times(0,5/4)\), the homogeneous Dirichlet boundary condition is imposed, and the exact solution is given by
\[
p=x(1-x)\sin(4\pi y/5),\qquad
f=\bigl[2+(4\pi/5)^2x(1-x)\bigr]\sin(4\pi y/5).
\]
The computed pressure on the level-2 grid is shown in Fig.~\ref{fig:mixed-rectangle} (right).

The aggregates contain on average 62.2--71.3 fine triangles, see Table \ref{tab:mixed-rectangle1p25-grid}. The final-level pressure converges at rates of \(1.00,2.00,3.02\) for \(k=0,1,2\), respectively, and the reconstructed pressure converges at rates of \(2.01,3.04,4.03\), see Table \ref{tab:mixed-rectangle1p25-convergence}.

\begin{table}[!htbp]
  \centering
  \caption{Grid sizes for the rectangle domain.}
  \label{tab:mixed-rectangle1p25-grid}
  \small
  \setlength{\tabcolsep}{3pt}
\begin{tabular}{@{}rrrr@{}}
\toprule
Level & Aggregate & Fine-grid & Avg. per  \\
      & elements  & elements  & aggregate \\
\midrule
1     & 34        & 2,114     & 62.2      \\
2     & 126       & 8,318     & 66.0      \\
3     & 466       & 33,104    & 71.0      \\
4     & 1,852     & 132,114   & 71.3      \\
\bottomrule
\end{tabular}
\end{table}

\begin{table}[!htbp]
  \centering
  \caption{$L^2$ errors and convergence rates on the rectangle.}
  \label{tab:mixed-rectangle1p25-convergence}
\begin{tabular}{@{}lr rr rr rr@{}}
\toprule
Method & $\ell$ & \multicolumn{2}{c}{Flux} & \multicolumn{2}{c}{Pressure} & \multicolumn{2}{c}{Reconstr. pressure} \\
\cmidrule(lr){3-4}\cmidrule(lr){5-6}\cmidrule(lr){7-8}
& & $\|\boldsymbol u-\boldsymbol u_{\lowH}\|$ & rate & $\|p-p_{\lowH}\|$ & rate & $\|p-p_{\lowH}^\star\|$ & rate \\
\midrule
\addlinespace[2pt]
$\mathrm{aggRT}_0/\mathrm{DG}_0$ & 1 & $1.487\times10^{-1}$ & -- & $3.636\times10^{-2}$ & -- & $1.404\times10^{-2}$ & -- \\
 & 2 & $7.606\times10^{-2}$ & 0.97 & $1.853\times10^{-2}$ & 0.97 & $3.686\times10^{-3}$ & 1.93 \\
 & 3 & $3.969\times10^{-2}$ & 0.94 & $9.433\times10^{-3}$ & 0.97 & $1.005\times10^{-3}$ & 1.87 \\
 & 4 & $1.972\times10^{-2}$ & 1.01 & $4.723\times10^{-3}$ & 1.00 & $2.502\times10^{-4}$ & 2.01 \\
\addlinespace[2pt]
$\mathrm{aggRT}_1/\mathrm{DG}_1$ & 1 & $1.817\times10^{-2}$ & -- & $4.500\times10^{-3}$ & -- & $9.904\times10^{-4}$ & -- \\
 & 2 & $4.813\times10^{-3}$ & 1.92 & $1.289\times10^{-3}$ & 1.80 & $1.276\times10^{-4}$ & 2.96 \\
 & 3 & $1.293\times10^{-3}$ & 1.90 & $3.407\times10^{-4}$ & 1.92 & $1.755\times10^{-5}$ & 2.86 \\
 & 4 & $3.249\times10^{-4}$ & 1.99 & $8.532\times10^{-5}$ & 2.00 & $2.135\times10^{-6}$ & 3.04 \\
\addlinespace[2pt]
$\mathrm{aggRT}_2/\mathrm{DG}_2$ & 1 & $1.228\times10^{-3}$ & -- & $3.940\times10^{-4}$ & -- & $3.841\times10^{-5}$ & -- \\
 & 2 & $1.883\times10^{-4}$ & 2.71 & $5.263\times10^{-5}$ & 2.90 & $2.778\times10^{-6}$ & 3.79 \\
 & 3 & $2.581\times10^{-5}$ & 2.87 & $7.179\times10^{-6}$ & 2.87 & $1.908\times10^{-7}$ & 3.86 \\
 & 4 & $3.281\times10^{-6}$ & 2.98 & $8.835\times10^{-7}$ & 3.02 & $1.164\times10^{-8}$ & 4.03 \\
\bottomrule
\end{tabular}
\end{table}

\subsection{Cloverleaf domain}
\label{subsec:mixed-three-arm}

The cloverleaf domain has a boundary defined by the polar curve
\[
  r(\theta)=0.71+0.25\cos\phi+0.04\cos(2\phi),
  \qquad \phi=3(\theta-\pi/2),
\]
and we impose inhomogeneous Dirichlet boundary conditions. The exact solution is the shifted Gaussian
\[
  p(x,y)=e^{-2X^2-Y^2},\qquad
  f(x,y)=(6-16X^2-4Y^2)p(x,y),
\]
where $X=x-1/5$ and $Y=y+1/10$. Figure~\ref{fig:mixed-cloverleaf} (right) displays the computed pressure on the level-1 grid.

Across the four levels, the average number of fine triangles per aggregate stays within 49.2--54.0, as listed in Table \ref{tab:mixed-three_arm-grid}. At the finest level, the pressure converges at the rates \(0.97,1.95,2.92\) for \(k=0,1,2\), respectively. After reconstruction these improve to \(1.95,2.95,3.91\), see Table \ref{tab:mixed-three-arm-convergence}.

\begin{table}[!htbp]
  \centering
  \caption{Grid sizes for the Cloverleaf domain.}
  \label{tab:mixed-three_arm-grid}
  \small
  \setlength{\tabcolsep}{3pt}
\begin{tabular}{@{}rrrr@{}}
\toprule
Level & Aggregate & Fine-grid & Avg. per  \\
      & elements  & elements  & aggregate \\
\midrule
1     & 51        & 2,747     & 53.9      \\
2     & 226       & 11,120    & 49.2      \\
3     & 860       & 44,412    & 51.6      \\
4     & 3,290     & 177,648   & 54.0      \\
\bottomrule
\end{tabular}
\end{table}

\begin{figure}[!htbp]
  \centering
  \includegraphics[width=0.35\linewidth,keepaspectratio]{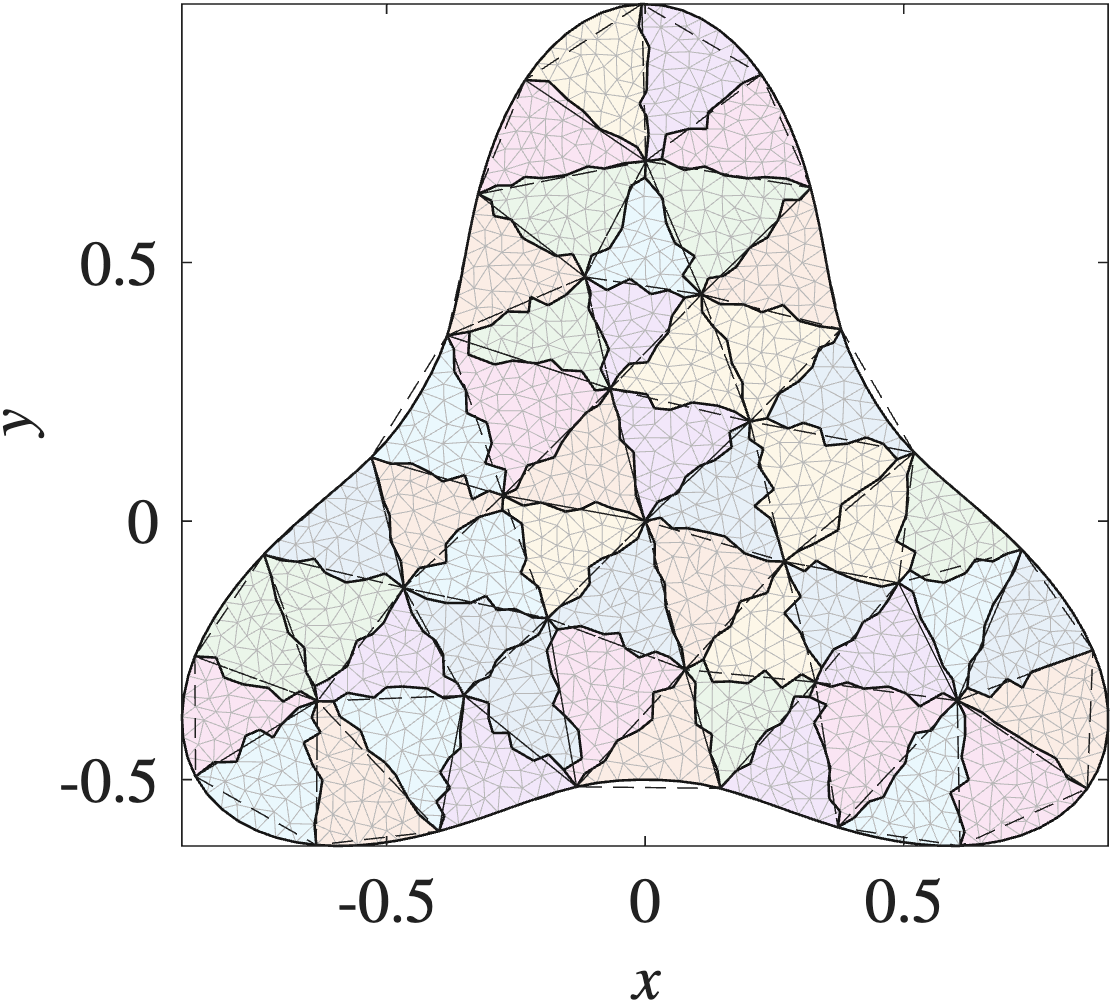}\hspace{0.06\linewidth}\includegraphics[width=0.42\linewidth,keepaspectratio]{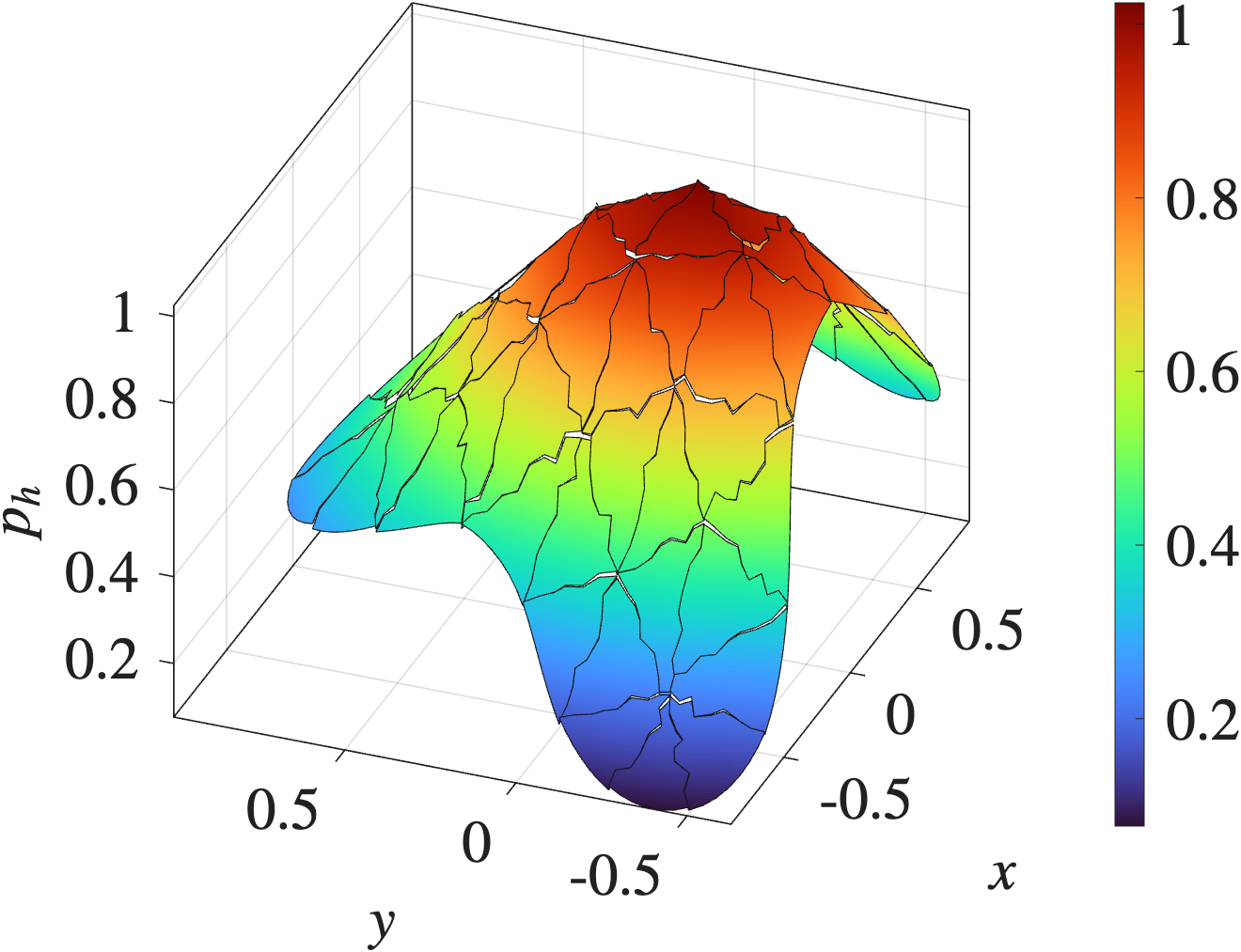}
  \caption{Cloverleaf domain, level~1. Aggregate grid (left) and computed $\mathrm{DG}_1$ pressure $p_{\lowH}$ (right).}
  \label{fig:mixed-cloverleaf}
\end{figure}

\begin{table}[!htbp]
  \centering
  \caption{$L^2$ errors and convergence rates on the Cloverleaf domain.}
  \label{tab:mixed-three-arm-convergence}
\begin{tabular}{@{}lr rr rr rr@{}}
\toprule
Method & $\ell$ & \multicolumn{2}{c}{Flux} & \multicolumn{2}{c}{Pressure} & \multicolumn{2}{c}{Reconstr. pressure} \\
\cmidrule(lr){3-4}\cmidrule(lr){5-6}\cmidrule(lr){7-8}
& & $\|\boldsymbol u-\boldsymbol u_{\lowH}\|$ & rate & $\|p-p_{\lowH}\|$ & rate & $\|p-p_{\lowH}^\star\|$ & rate \\
\midrule
\addlinespace[2pt]
$\mathrm{aggRT}_0/\mathrm{DG}_0$ & 1 & $1.381\times10^{-1}$ & -- & $6.767\times10^{-2}$ & -- & $1.153\times10^{-2}$ & -- \\
 & 2 & $6.580\times10^{-2}$ & 1.07 & $3.329\times10^{-2}$ & 1.02 & $2.713\times10^{-3}$ & 2.09 \\
 & 3 & $3.362\times10^{-2}$ & 0.97 & $1.658\times10^{-2}$ & 1.01 & $6.983\times10^{-4}$ & 1.96 \\
 & 4 & $1.705\times10^{-2}$ & 0.98 & $8.460\times10^{-3}$ & 0.97 & $1.802\times10^{-4}$ & 1.95 \\
\addlinespace[2pt]
$\mathrm{aggRT}_1/\mathrm{DG}_1$ & 1 & $1.084\times10^{-2}$ & -- & $5.831\times10^{-3}$ & -- & $5.937\times10^{-4}$ & -- \\
 & 2 & $2.439\times10^{-3}$ & 2.15 & $1.399\times10^{-3}$ & 2.06 & $6.588\times10^{-5}$ & 3.17 \\
 & 3 & $6.146\times10^{-4}$ & 1.99 & $3.513\times10^{-4}$ & 1.99 & $8.190\times10^{-6}$ & 3.01 \\
 & 4 & $1.592\times10^{-4}$ & 1.95 & $9.102\times10^{-5}$ & 1.95 & $1.060\times10^{-6}$ & 2.95 \\
\addlinespace[2pt]
$\mathrm{aggRT}_2/\mathrm{DG}_2$ & 1 & $7.722\times10^{-4}$ & -- & $3.954\times10^{-4}$ & -- & $3.054\times10^{-5}$ & -- \\
 & 2 & $8.711\times10^{-5}$ & 3.15 & $4.705\times10^{-5}$ & 3.07 & $1.716\times10^{-6}$ & 4.15 \\
 & 3 & $1.091\times10^{-5}$ & 3.00 & $5.611\times10^{-6}$ & 3.07 & $1.039\times10^{-7}$ & 4.05 \\
 & 4 & $1.447\times10^{-6}$ & 2.91 & $7.410\times10^{-7}$ & 2.92 & $6.900\times10^{-9}$ & 3.91 \\
\bottomrule
\end{tabular}
\end{table}

\section{Conclusion}
\label{sec:conclusion}

In this paper, we introduce an aggregated grid mixed finite element method for solving the diffusion problem in its first order form. The construction begins with the standard Raviart--Thomas discretization on the background grid, but the flux degrees of freedom on the fine elements are replaced by moments of RT type associated with the edges of the aggregates. Since the resulting flux space is not globally $H(\operatorname{div})$ conforming in the standard sense, the mixed bilinear form is modified to include a penalty term that weakly enforces continuity of the normal flux across aggregate interfaces. The numerical experiments confirm the expected stability and approximation behavior on the aggregated grids. Future directions include the extension of the proposed method to more general heterogeneous and three-dimensional problems.

\section*{Acknowledgements}

This work was supported by the Strategic Priority Research Program of the Chinese Academy of Sciences, Grant No. XDB0640000 and XDB0640300, the National Natural Science Foundation of China under Grant No. 12171464 and 62231016.

\renewcommand{\bibsection}{\section*{\refname}}

\bibliographystyle{elsarticle-num}
\bibliography{refs}

\end{document}